\documentclass[11pt]{article}

\usepackage[T1]{fontenc}
\usepackage{lmodern}
\usepackage[margin=1.15in]{geometry}
\usepackage{microtype}
\usepackage{mathtools,amssymb,amsthm}
\usepackage{enumitem}
\usepackage{needspace}
\usepackage{xcolor}
\usepackage{tikz}
\usetikzlibrary{arrows.meta,calc,positioning}
\usepackage[hyperfootnotes=false,colorlinks=true,linkcolor=blue!55!black,citecolor=blue!55!black,
  urlcolor=blue!55!black]{hyperref}
\hypersetup{
  pdftitle={Higher-Degree Special Open Sets and Rectangular Brill--Noether Obstructions on Metric Graphs},
  pdfauthor={Ye Luo}
}

\newtheorem{theorem}{Theorem}[section]
\newtheorem{proposition}[theorem]{Proposition}
\newtheorem{lemma}[theorem]{Lemma}
\newtheorem{corollary}[theorem]{Corollary}
\theoremstyle{definition}
\newtheorem{definition}[theorem]{Definition}
\newtheorem{example}[theorem]{Example}
\theoremstyle{remark}
\newtheorem{remark}[theorem]{Remark}

\DeclareMathOperator{\Div}{Div}
\DeclareMathOperator{\Pic}{Pic}
\DeclareMathOperator{\Sym}{Sym}
\DeclareMathOperator{\supp}{supp}
\DeclareMathOperator{\Supp}{Supp}
\DeclareMathOperator{\indeg}{indeg}
\DeclareMathOperator{\outdeg}{outdeg}

\newcommand{\cO}{\mathcal O}
\newcommand{\cU}{\mathcal U}

\newcommand{\cR}{\mathcal R}

\title{Higher-Degree Special Open Sets and Rectangular Brill--Noether Obstructions on Metric Graphs}
\author{Ye Luo}
\date{}

\begin{document}

\maketitle
\begingroup
  \renewcommand{\thefootnote}{}
  \hypersetup{urlcolor=black}
  \footnotetext{%
    \begin{tabular}[t]{@{}l@{}}
      \textsc{School of Informatics, Xiamen University, Xiamen, Fujian 361005, China}\\
      \textit{E-mail address:} \href{mailto:luoye@xmu.edu.cn}{\texttt{luoye@xmu.edu.cn}}
    \end{tabular}}
\endgroup
\vspace{-1.5em}

\begin{abstract}
Let $D$ be a divisor on a metric graph $\Gamma$ of genus $g\ge 1$.
The rank of $D$ determines whether the locus
$\mathcal U_k(D)=\{E\in\operatorname{Sym}^k(\Gamma):|D-E|=\varnothing\}$
is empty, but not how many connected components it has.
We extend the notion of a special open set to symmetric powers of metric
graphs and prove that every component of $\mathcal U_k(D)$ is special.
In particular, every rank-determining set supports a divisor in each
component.  If $\deg D=g$ and $r(D)=0$, then $\mathcal U_1(D)$ is a
nonempty special open set.  For $2\le k<g$, we prove that
$\mathcal U_k(D)$ is nonempty and path-connected when $\deg D\le 2k-2$
and has at most $\binom{g}{k}$ components when $\deg D=2k-1$.
On a bouquet of $g$ circles, adding a single chip at the common vertex
can split a connected obstruction locus into exactly $\binom{g}{k}$
components without changing the rank.  For $k\ge g$, the obstruction
locus is path-connected whenever nonempty.  We obtain these bounds by
studying rectangular Brill--Noether obstructions.  For $1\le k\le g$
and $\deg D=2k-1$, the locus of pairs of effective divisors $(E,F)$
of degrees $k$ and $g-k$ satisfying $|D-E+F|=\varnothing$ projects onto
$\mathcal U_k(D)$.  Each of its connected components maps onto the
complement of the tropical theta divisor under $(E,F)\mapsto[D-E+F]$.
\end{abstract}

\section{Introduction}

Let $\Gamma$ be a compact connected metric graph of genus $g$, the
number of its independent cycles.  We regard $\Gamma$ as a compact
unweighted tropical curve.  The complete linear system
$|D|=\{D'\geq0:D'\sim D\}$ of a divisor $D$ \emph{covers} a configuration
of points if some member contains all of them, with their prescribed
multiplicities.  Identifying a configuration of $k$ points with an
effective divisor $E\in\Sym^k(\Gamma)$, we write
\[
  \Supp_k(|D|):=\{E\in\Sym^k(\Gamma):|D-E|\neq\varnothing\},
  \qquad
  \cU_k(D):=\Sym^k(\Gamma)\setminus\Supp_k(|D|).
\]
A system of rank $r\ge0$ covers every configuration of $r$ points and
misses some configuration of $r+1$.  The rank does not determine how
the missed configurations are distributed in the symmetric product.
We call the connected components of $\cU_k(D)$ its \emph{obstruction
chambers}.

Consider three circles meeting at a point $v$.  Both $2(v)$ and $3(v)$
have rank one, yet $\cU_2(2(v))$ is path-connected and $\cU_2(3(v))$
has three chambers.  To see how the extra chip separates missed pairs,
fix $p\ne v$ on the first circle and move $q$ from the second to the
third through $v$.  When $q\ne v$, neither system covers $(p)+(q)$.
At $q=v$, the pair is still missed by $|2(v)|$ since $(p)\not\sim(v)$,
but it is covered by $|3(v)|$ since $(p)+(p^*)\sim2(v)$, where $p^*$
is the inverse of $p$ on its circle based at $v$.  In fact the pairs
missed by $|3(v)|$ have their points on distinct punctured circles,
one chamber for each choice of two circles
(Theorem~\ref{thm:intro-higher-degree}\ref{itm:interior-connectivity}
and Example~\ref{ex:rose-chamber}).

On a smooth projective irreducible curve over an algebraically closed
field, the covered configurations form the classical subordinate locus
\cite{Mattuck1965,AproduSernesi2017,BastianelliKouvidakisLopezViviani2020}.
Its complement, when nonempty, is irreducible and, over $\mathbb C$,
analytically path-connected (Appendix~\ref{app:algebraic-subordinate}).
On a metric graph, the topology of the complement already matters
in degree one.  Each
component of the complement of the swept support
$\Supp(|D|)=\bigcup_{D'\in|D|}\supp(D')$ is an ordinary special open
set \cite[Lemma~3.7]{Luo2011}.  For a proper nonempty connected open set
this means that each component of its complement has a boundary point
with at least two directions leaving that component.

These open sets characterize rank determination: a nonempty
$A\subseteq\Gamma$ is rank-determining if and only if it meets every
nonempty special open set \cite[Theorem~3.16]{Luo2011}.  By definition,
such an $A$ supports a missed configuration whenever one exists.
For instance, one missed pair supported on $A$ suffices to certify
$r(3(v))<2$.  In fact $A$ supports a missed pair in \emph{each} of
the three chambers.  More generally, we show that $\Sym^k(A)$ meets
every chamber of $\cU_k(D)$ for every $D$ and $k\ge1$.

This conclusion follows by fixing $k-1$ chips and varying the remaining
one.  For $F\in\Sym^{k-1}(\Gamma)$ and $\Omega\subseteq\Sym^k(\Gamma)$, the last
chip ranges over $\Omega[F]=\{p\in\Gamma:F+(p)\in\Omega\}$.  For the
obstruction locus,
\[
  \cU_k(D)[F]=\Gamma\setminus\Supp(|D-F|).
\]
The full slice can be disconnected: for $D=3(v)$ and the fixed $p$
above, it consists of the other two punctured circles.  We call a nonempty
connected open set $\Omega$ \emph{degree-$k$ special} if each component
of every nonempty slice $\Omega[F]$ is an ordinary special open set.
Such a set meets $\Sym^k(A)$ for every rank-determining $A$: each chip
can be moved in turn onto $A$ within its slice component while the
configuration remains in $\Omega$.
For each fixed $k\geq1$, this intersection property for all degree-$k$
special open sets also characterizes rank-determining sets
(Proposition~\ref{prop:higher-rank-determining}).

Write $\pi_0(X)$ for the set of connected components of a space $X$ and
$\#\pi_0(X)$ for its cardinality.  When $g=0$, $\Gamma$ is a tree and
linear equivalence is determined by degree: $\cU_k(D)$ is empty for
$k\leq\deg D$ and is all of $\Sym^k(\Gamma)$ otherwise.

\begin{theorem}[Higher-degree obstruction chambers]
\label{thm:intro-higher-degree}
Assume $g\geq1$.  For every divisor $D$ on $\Gamma$ and every integer
$k\geq1$, the following hold.
\begin{enumerate}[label=\textup{(\roman*)}]
\item\label{itm:special-chambers} Every connected component of $\cU_k(D)$ is a degree-$k$ special open
  set.
\item\label{itm:finite-chamber-test} Every connected component of $\cU_k(D)$ meets
  $\Sym^k(A)$ for every finite rank-determining set $A\subseteq\Gamma$.
  If $m_\Gamma$ is the minimum cardinality of a rank-determining set on
  $\Gamma$, then
  \[
    \#\pi_0\bigl(\cU_k(D)\bigr)
    \leq\binom{k-1+\min\{m_\Gamma,g\}}{k}.
  \]
\item\label{itm:degree-one} If $k=1$, $\deg D=g$, and $r(D)=0$, then
  $\cU_1(D)=\Gamma\setminus\Supp(|D|)$ is a nonempty special open set.
\item\label{itm:interior-connectivity} If $2\leq k\leq g-1$ and $\deg D\le 2k-2$, then
  $\cU_k(D)$ is nonempty and path-connected.
\item\label{itm:sharp-chamber-bound} If $1\le k\le g$ and $\deg D=2k-1$, then
  $\#\pi_0\bigl(\cU_k(D)\bigr)\leq\binom{g}{k}$.
\item\label{itm:high-connectivity} If $k\ge g$, then $\cU_k(D)$ is nonempty and path-connected for
  $\deg D\le g+k-1$, and empty for $\deg D\ge g+k$.
\end{enumerate}
\end{theorem}

In part~\ref{itm:finite-chamber-test}, a rank-determining set works
for all $D,k$, whereas $g$ suitably chosen points suffice for fixed
$D,k$.

The three-circle example illustrates the sharpness of
parts~\ref{itm:interior-connectivity} and~\ref{itm:sharp-chamber-bound}.
More generally, consider $g$ circles meeting at $v$.  For $2\le k<g$,
both $(2k-2)(v)$ and $(2k-1)(v)$ have rank $k-1$, but the chamber
count jumps from one to $\binom gk$ (Example~\ref{ex:rose-chamber}).

To explain the critical degree $2k-1$ in parts~\ref{itm:interior-connectivity}
and~\ref{itm:sharp-chamber-bound}, we return to an arbitrary metric graph
$\Gamma$ of genus $g\ge1$.  Let $D$ be a divisor of degree $d$ on $\Gamma$.
If $E\in\cU_k(D)$, Riemann--Roch gives $d-k\le g-1$.
Lemma~\ref{lem:ineffective-completion} gives an effective divisor $F$
of degree $g+k-1-d$ such that
\[
  [D-E+F]\in O:=\Pic^{g-1}(\Gamma)\setminus W_{g-1},
\]
where $W_{g-1}$ is the locus of effective classes, a translate of the
tropical theta divisor \cite[Corollary~8.6]{MikhalkinZharkov2008}.
The source of $(E,F)\mapsto[D-E+F]$ is a product of symmetric powers
of dimension $\deg E+\deg F=g+2k-1-d$.  For $d\le 2k-2$, this exceeds
the dimension $g$ of the Picard torus.  At $d=2k-1$, the two dimensions
coincide.

Write $u=\deg E$ and $v=\deg F$, so that $d=g-1+u-v$.  The
Brill--Noether number $\rho(g,u,d)=g-(u+1)(v+1)$ is $g$ minus the
area of a $(u+1)\times(v+1)$ rectangle.  We define the
\emph{rectangular obstruction locus} via the signed Abel map:
\[
  \Phi_D:\Sym^u(\Gamma)\times\Sym^v(\Gamma)\longrightarrow\Pic^{g-1}(\Gamma),
  \qquad (E,F)\longmapsto[D-E+F],
\]
\[
  \cR_{u,v}(D)=\Phi_D^{-1}(O)
     =\{(E,F):|D-E+F|=\varnothing\}.
\]
Here $\Sym^0(\Gamma)=\{0\}$ and $K$ denotes the canonical divisor of
$\Gamma$.  Since the residual of $D-E+F$ is $(K-D)-F+E$, a nonempty
one-chip slice in either factor is the omitted locus of a rank-zero
divisor of degree $g$.  For $g\ge1$ this is a nonempty special open set by
Theorem~\ref{thm:intro-higher-degree}\ref{itm:degree-one}.

\Needspace{17\baselineskip}
\begin{theorem}[Rectangular obstruction chambers]
\label{thm:intro-rectangular}
Let $u,v\ge0$ be integers and let $D$ be a divisor of degree $g-1+u-v$.
\begin{enumerate}[label=\textup{(\roman*)},itemsep=3pt]
\item $\cR_{u,v}(D)$ is open and is a finite union of relatively open
  polyhedra.  Every nonempty one-chip slice in either factor is an
  ordinary special open set.
\item $\cR_{u,v}(D)\ne\varnothing$ if and only if $r(D)<u$.
\item\label{itm:rectangular-test} Every connected component of
  $\cR_{u,v}(D)$ meets $\Sym^u(A)\times\Sym^v(A)$ for every finite
  rank-determining set $A$.  For the minimum cardinality $m_\Gamma$ of
  such a set,
  \[
    \#\pi_0\bigl(\cR_{u,v}(D)\bigr)
    \le \binom{m_\Gamma+u-1}{u}\binom{m_\Gamma+v-1}{v}.
  \]
\item The map $(E,F)\mapsto(F,E)$ induces a homeomorphism
  $\cR_{u,v}(D)\simeq\cR_{v,u}(K-D)$.
\item\label{itm:rectangular-connected} If $u+v>g$, then $\cR_{u,v}(D)$
  is nonempty and path-connected.
\item\label{itm:rectangular-critical} If $u+v=g$, then
  \[
    1\le\#\pi_0\bigl(\cR_{u,v}(D)\bigr)\le\binom gu.
  \]
  For every connected component $C$ of $\cR_{u,v}(D)$, the
  restriction $\Phi_D|_C:C\to O$ is surjective.
\end{enumerate}
\end{theorem}

The first projection relates the two theorems:
\[
  \operatorname{pr}_1\bigl(\cR_{u,v}(D)\bigr)=\cU_u(D).
\]
For $u=k$ and $v=g+k-1-d\ge0$, the inequality $d<2k-1$ gives
$u+v>g$, so the image is path-connected.  At $d=2k-1$, each ordinary
chamber contains the projection of a rectangular chamber.  In
particular, for \emph{every} class $\xi\in O$ and every chamber $C$ of
$\cU_k(D)$, there are $E\in C$ and $F\in\Sym^{g-k}(\Gamma)$ with
$[D-E+F]=\xi$.

The geometric argument applies to the signed Abel map $\Phi_D$ over
\emph{any} nonempty connected open subset of $\Pic^{g-1}(\Gamma)$
(Proposition~\ref{prop:signed-abel-open}).  We realize $\Gamma$ as
the skeleton of an algebraic curve.  For $u+v>g$, a connectedness
theorem of Debarre gives connected fibers of the algebraic difference
map.  For $u+v=g$, the map is generically finite of degree $\binom gu$.
Over a general algebraic point tropicalizing into the chosen open set,
the tropicalization of a single fiber meets every component of the
inverse image under $\Phi_D$.  The degree of the algebraic map thus
bounds the number of chambers.

For the Brill--Noether locus $W_d^u(\Gamma)$ of classes of rank at
least $u$, the proof of \cite[Proposition~3.7]{LimPaynePotashnik2012}
expresses $W_d^u(\Gamma)$ as a finite intersection of translates of
$W_{d-u}$.  A second rank test, applied to the residual system, replaces
these by translates of $W_{g-1}$.  Equivalently, $W_d^u(\Gamma)$ is
empty precisely when the translates $O+[E-F]$ indexed by test pairs
on $A$ cover $\Pic^d(\Gamma)$
(Corollary~\ref{cor:finite-theta-cover}).
Theorem~\ref{thm:intro-rectangular}\ref{itm:rectangular-test} locates
such a pair in each chamber for each class outside $W_d^u(\Gamma)$.

Section~\ref{sec:preliminaries} proves the degree-$g$ assertion by
directed paths.  Section~\ref{sec:higher-special} develops the slice
criterion and its boundary consequences, proves the rectangular
theorem, and deduces the ordinary chamber bounds and the finite
theta-cover criterion.  Section~\ref{sec:connections} compares
specialization of subordinate divisors with specialization of
Weierstrass weights.  Appendix~\ref{app:algebraic-subordinate} recalls
the algebraic setting.  Appendices~\ref{app:burning-proof}
and~\ref{app:polyhedral-connectivity} give alternative proofs of the
degree-$g$ assertion and the connectivity range, respectively.

\section{Reduced divisors and ordinary special open sets}\label{sec:preliminaries}

We recall reduced divisors, Dhar's burning algorithm, and ordinary special
open sets.  We then determine the complement of the ordinary support in
divisor degree $g$.

\subsection{Divisors and reduced representatives}

A \emph{divisor} on $\Gamma$ is a finite integral linear combination of points
of $\Gamma$.  A continuous piecewise-linear function with integral slopes has
a principal divisor, and linear equivalence of divisors is denoted by $\sim$.
The rank of $D$ is $-1$ when $|D|=\varnothing$; for $r\geq 0$, one has
$r(D)\geq r$ exactly when
\[
  |D-E|\neq\varnothing
  \quad\text{for every effective divisor $E$ of degree $r$.}
\]
In particular,
\begin{equation}\label{eq:support-test}
  q\in\Supp(|D|)
  \quad\Longleftrightarrow\quad
  |D-(q)|\neq\varnothing.
\end{equation}

Let $X\subseteq\Gamma$ be closed with finitely many connected components.  For
$x\in\partial X$, let $\outdeg_X(x)$ be the number of tangent directions at
$x$ that leave $X$.  The point $x$ is \emph{saturated with respect to $X$ and
$D$} if
\[
  D(x)\geq\outdeg_X(x).
\]
Fix $q\in\Gamma$.  A divisor $D$ is \emph{$q$-reduced} if it is nonnegative on
$\Gamma\setminus\{q\}$ and every nonempty closed connected subset
$X\subseteq\Gamma\setminus\{q\}$ has a nonsaturated boundary point.  Every
divisor class has a unique $q$-reduced representative
\cite[Theorem~2.3]{Luo2011}.

Dhar's burning algorithm originated in the study of Abelian sandpiles
\cite{Dhar1990}.  We use its metric-graph formulation from
\cite[Section~2.2]{Luo2011}.  Assume $D$ is effective away from $q$.
Start a fire at $q$ and place $D(x)$ firefighters at every $x\neq q$.  A point burns when it is attacked from more
than $D(x)$ tangent directions.  The fire burns all of $\Gamma$ exactly when
$D$ is $q$-reduced.  If it stops, each boundary point of the final unburnt
locus is saturated.

\subsection{Special open sets}

The notion of a special open set was introduced in
\cite[Definition~3.2]{Luo2011} in the study of rank-determining sets.  We
recall its definition in the form used throughout this paper.

\begin{definition}\label{def:special-open}
An open subset $U\subseteq\Gamma$ is \emph{special} if $U=\varnothing$, if
$U=\Gamma$, or if $U$ is connected and every connected component $X$ of
$\Gamma\setminus U$ has a boundary point $x$ such that
\[
  \outdeg_X(x)\geq 2.
\]
The cases $U=\varnothing$ and $U=\Gamma$ are called trivial.
\end{definition}

Special open sets characterize rank-determining subsets of a metric
graph: a nonempty set is rank-determining precisely when it meets
every nonempty special open set \cite[Theorem~3.16]{Luo2011}.

The closure of a nontrivial special open set has positive genus, and at
most $g$ pairwise disjoint nontrivial special open sets can occur in
$\Gamma$ \cite[Lemma~3.5]{Luo2011}.  The open set itself can be an
interval: a circle with one point removed is special.

\subsection{The ordinary support in divisor degree \texorpdfstring{$g$}{g}}
\label{sec:path-proof}

For an arbitrary divisor, the complement of its swept support is a
finite disjoint union of special open sets \cite[Lemma~3.7]{Luo2011}.
For a divisor of degree $g\geq1$ and rank zero, we show that the complement
itself is a nonempty special open set.  The argument makes explicit
a consequence of the orientation method in
\cite[proof of Theorem~6.3]{Backman2017}.  There, unique reachability
from a root gives a special open set, and path reversal relates multiple
reachability to effectivity.  We spell out both implications for a
fixed divisor class, using its break representative to identify the
entire omitted locus.  Compare also the rooted orientations in
\cite[proof of Theorem~8.5]{MikhalkinZharkov2008}.

On a finite subdivision of $\Gamma$, a full orientation $\cO$ directs
every edge.  Its divisor is
\[
  D_{\cO}=\sum_{x\in\Gamma}(\indeg_{\cO}(x)-1)(x);
\]
at an interior point of a directed edge the coefficient is zero.  We
call $\cO$ \emph{$q$-connected} if every point is reachable from $q$ by
a directed path.  If $\cO$ is acyclic, $|D_{\cO}|=\varnothing$ by
\cite[Lemma~7.8]{MikhalkinZharkov2008}: with their outdegree convention,
$D_{\cO}$ is the moderator of the reversed orientation.

We need an orientation that is both $q$-connected and acyclic.
Suppose that an effective $q$-reduced divisor $A$ has degree $g$ and
$A(q)=0$.  Choose a loopless model $G$ with $q$ and $\supp(A)$ among
its vertices.  List $q$ first.  As long as unlisted vertices remain,
take a connected component $X$ of the subgraph they induce, including
its closed edges.  Reducedness gives a vertex $v$ of $X$ with more
than $A(v)$ edges going to listed vertices; append $v$ to the list.
Orient each edge from its earlier to its later endpoint.  This is an
acyclic orientation, and each vertex other than $q$ has an incoming edge
from an earlier vertex, so it is $q$-connected.  Moreover
$\indeg_{\cO}(v)\ge A(v)+1$ for every $v\ne q$.  Summing over those
vertices gives equality throughout, since both sides sum to
$|E(G)|=g+|V(G)|-1$.  Thus $A=D_{\cO}+(q)$.  This is the burning-order
construction of a moderator in
\cite[Lemma~7.9 and Corollary~7.10]{MikhalkinZharkov2008}, with all
arrows pointing away from the root in the burning order.

\begin{proof}[Proof of Theorem~\ref{thm:intro-higher-degree}\ref{itm:degree-one}]
Let $D$ have degree $g\geq1$ and rank zero.  Its class has a unique \emph{break
divisor} $B$: for some finite model and spanning tree it consists of
one chip on each closed edge outside the tree
\cite[Theorem~1.1]{ABKS2014}.  Thus $|D|=|B|$.  Since $r(D)=0$,
the support test \eqref{eq:support-test} gives a point $p\notin\Supp(|D|)$.

For any $q\in\Gamma$ we first claim that
\begin{equation}\label{eq:reduced-point-criterion}
  q\notin\Supp(|D|)
  \quad\Longleftrightarrow\quad B(q)=0\ \text{and $B$ is $q$-reduced}.
\end{equation}
If $q$ lies outside the swept support, the $q$-reduced member $A$ of
$|D|$ has $A(q)=0$.  The construction above gives a $q$-connected
acyclic orientation with $A=D_{\cO}+(q)$.  The divisor obtained by
adding $(q)$ to the divisor of a $q$-connected orientation is a break
divisor \cite[Lemma~3.3]{ABKS2014}.  Uniqueness in the class gives
$A=B$.  Conversely, if $B$ is $q$-reduced, then $B$ is the $q$-reduced
representative of the class.  If $q$ belonged to $\Supp(|D|)$ that
representative would have positive coefficient at $q$
\cite[Corollary~2.17(i)]{Luo2011}.  This proves the claim.

In particular $B(p)=0$ and $B$ is $p$-reduced.  Fix the $p$-connected
acyclic orientation supplied by the burning order, so that
\begin{equation}\label{eq:B-orientation}
  B=D_{\cO}+(p).
\end{equation}
Counting the constant path at $p$, we will prove the identity
\begin{equation}\label{eq:unique-path-locus}
  \Gamma\setminus\Supp(|D|)
  =\{q\in\Gamma:\text{there is exactly one directed path $p\to q$ in $\cO$}\}.
\end{equation}
Paths are considered on a common subdivision containing their endpoints.
Let $P$ be a directed path from $p$ to $q\ne p$, and reverse its edges
to obtain $\cO^P$.  Only the indegrees at the two ends change, so
\[
  D_{\cO^P}=D_{\cO}+(p)-(q)=B-(q).
\]
The orientation $\cO^P$ is acyclic exactly when $P$ is unique.
Indeed, a second directed path $Q$ gives a nonzero circulation $Q-P$
which, after common edges cancel, is nonnegative in $\cO^P$ and hence
contains a directed cycle.  Conversely, a simple directed cycle of
$\cO^P$, added to $P$ as a signed flow in $\cO$, gives a nonnegative
integral unit flow from $p$ to $q$ distinct from $P$: on any reversed
edge the cycle cancels one unit of $P$.  Decomposing this flow into a
path and cycles yields a second path, since $\cO$ has no directed cycle.

If $P$ is unique, the acyclic orientation $\cO^P$ therefore gives
$|B-(q)|=\varnothing$, so $q\notin\Supp(|D|)$.  Conversely, suppose
$q\notin\Supp(|D|)$.  By \eqref{eq:reduced-point-criterion}, $B(q)=0$
and $B$ is $q$-reduced.  So is $B-(q)$, since changing the coefficient
at the root does not affect the reducedness test.  If $P$ were not
unique, let $C$ be a directed cycle in $\cO^P$, and let $X$ be the
union of $C$ and all vertices and closed directed edges reachable from
$C$.  This is a closed connected subgraph disjoint from $q$: the
coefficient $D_{\cO^P}(q)=-1$ makes $q$ a source.  At each boundary
vertex $x$ of $X$ every exterior direction points into $X$, while at
least one incoming direction comes from inside $X$.  Hence
\[
  (B-(q))(x)=\indeg_{\cO^P}(x)-1\ge\outdeg_X(x).
\]
Every boundary point is saturated, contradicting $q$-reducedness.
This proves \eqref{eq:unique-path-locus}, including $q=p$ since $\cO$
is acyclic.

Every initial segment of a unique directed path from $p$ is itself
unique: another path to an intermediate point followed by the terminal
segment would give a second path to the endpoint.  Acyclicity ensures
this concatenation cannot revisit a vertex.  Thus each omitted point
is joined to $p$ \emph{within} the omitted locus.  Hence the component
containing $p$ is the entire omitted locus.  By the special-open
decomposition \cite[Lemma~3.7]{Luo2011}, it is a nonempty special open set.
\end{proof}

Appendix~\ref{app:burning-proof} gives a second proof by burning the
components of $\Gamma\setminus\supp(B)$ in turn.

\section{Higher-degree special open sets}\label{sec:higher-special}

Fixing all but one chip reduces a rank test on a symmetric power to
the degree-one problem of Section~\ref{sec:preliminaries}.  This
observation gives both a finite test in each chamber and a description
of its boundary along one-chip slices.  To count chambers we then
complete a missed configuration to a pair of effective divisors and
study the resulting signed Abel map.  Projecting back to the first
factor gives the bounds of Theorem~\ref{thm:intro-higher-degree}.

\subsection{Higher supports and marked-chip slices}

Recall that the effective divisors of degree $k$ form the symmetric product
\[
  \Div^k_+(\Gamma)\cong
  \Sym^k(\Gamma):=\Gamma^k/\mathfrak S_k,
\]
equipped with the quotient topology.  A finite model of $\Gamma$ induces a
finite polyhedral structure on $\Sym^k(\Gamma)$.  In particular, it is locally
path-connected, so the connected components of an open subset are themselves
open and path-connected.  The following construction extends the swept
support $\Supp(|D|)\subseteq\Gamma$ to every symmetric power.

\begin{definition}[Higher support and obstruction locus]
\label{def:higher-support}
Let $D$ be a divisor and let $k\geq0$.  Its \emph{degree-$k$ support} is
\[
  \Supp_k(|D|)
  :=\{E\in\Sym^k(\Gamma):|D-E|\neq\varnothing\}.
\]
Its \emph{degree-$k$ obstruction locus} is
\[
  \cU_k(D):=\Sym^k(\Gamma)\setminus\Supp_k(|D|)
  =\{E\in\Sym^k(\Gamma):r(D-E)=-1\}.
\]
A connected component of $\cU_k(D)$ is an \emph{obstruction chamber}.
\end{definition}

For $k=1$ we recover $\Supp(|D|)$.  If $r(D)=r\ge0$, then
\begin{equation}\label{eq:first-obstruction-degree}
  \Supp_k(|D|)=\Sym^k(\Gamma)\quad(0\le k\le r),
  \qquad
  \cU_{r+1}(D)\ne\varnothing.
\end{equation}

Write $d=\deg D$, let $a_k:\Sym^k(\Gamma)\to\Pic^k(\Gamma)$ be the
Abel--Jacobi map, and put $W_m=a_m(\Sym^m(\Gamma))$ for $m\ge0$ and
$W_m=\varnothing$ for $m<0$.  Since $|D-E|\ne\varnothing$ exactly
when $[D]-[E]\in W_{d-k}$,
\begin{equation}\label{eq:subordinate-abel-jacobi}
  \Supp_k(|D|)=a_k^{-1}\bigl([D]-W_{d-k}\bigr).
\end{equation}
Here $[D]-W_{d-k}$ denotes the set of classes $[D]-z$ with
$z\in W_{d-k}$.  Compactness of $W_{d-k}$ gives closedness of the
support.  The incidence description below also gives a finite
subdivision adapted to it.

\begin{proposition}[Finite polyhedrality]\label{prop:finite-polyhedrality}
For every divisor $D$ and every $k\ge0$, the higher support
$\Supp_k(|D|)$ is a finite polyhedral subset of $\Sym^k(\Gamma)$.
Its complement is a finite union of relatively open polyhedra and
has finitely many connected components.
\end{proposition}

\begin{proof}
We may assume $|D|\ne\varnothing$ and $0\le k\le d$.
A finite model of
$\Gamma$ gives $|D|$ a finite polytopal cell structure inside the symmetric
power \cite[Section~4]{HaaseMusikerYu2012}.  We describe the required
refinement on one closed cell $\sigma$.  After subdividing the model at the
fixed support points, every divisor represented by a point $t\in\sigma$ has
the form
\begin{equation}\label{eq:polyhedral-cell-divisor}
  D_t=D_{\sigma}^{\mathrm{fix}}
      +\sum_{j=1}^{N_\sigma}m_j\bigl(x_j(t)\bigr),
\end{equation}
where the integers $m_j>0$ are constant on $\sigma$, the fixed part is
supported at model vertices, and each moving position $x_j(t)$ depends
integral-affinely on the cell parameters.  Faces of $\sigma$ account for
collisions of moving groups and for their arrival at vertices.

To specify an effective divisor $E\leq D_t$ of degree $k$, choose integers
$0\leq e_j\leq m_j$ and a sub-divisor
$E^{\mathrm{fix}}\leq D_{\sigma}^{\mathrm{fix}}$ such that
\[
  \deg(E^{\mathrm{fix}})+\sum_j e_j=k.
\]
There are only finitely many such choices.  For a fixed choice, the pairs in
the incidence space are the graph, over $\sigma$, of the integral-affine map
\[
  t\longmapsto
  E_t^{\mathrm{sub}}=E^{\mathrm{fix}}+
       \sum_j e_j\bigl(x_j(t)\bigr).
\]
After a finite subdivision at the collision faces, this graph is a polyhedron
in $|D|\times\Sym^k(\Gamma)$.  Taking all cells $\sigma$ and all finite
selection data gives the incidence set
\[
  I_k(D)=\{(D',E)\in|D|\times\Sym^k(\Gamma):E\leq D'\}
\]
as a finite union of compact polyhedra.  Conversely, every pair $(D',E)$ with
$E\leq D'$ is recorded by one of these choices, including pairs on collision
faces, so the construction exhausts $I_k(D)$.

Projection to the second factor is integral affine on each incidence
polyhedron, and its image is exactly $\Supp_k(|D|)$.  A linear image of a
polyhedron is polyhedral; because there are only finitely many compact pieces,
their images form a finite closed polyhedral set after passing to a common
subdivision of $\Sym^k(\Gamma)$.  Subdividing once more along its faces makes
the complement a finite union of relatively open polyhedra.  A finite
polyhedral complex has only finitely many connected components, proving the
second assertion.
\end{proof}

More generally, let $W_m^s(\Gamma)=\{[A]\in\Pic^m(\Gamma):r(A)\ge s\}$
for $s\ge0$.  Imposing a rank condition after subtracting $E$ gives
the nested supports
\begin{equation}\label{eq:nested-support-abel-jacobi}
  \Supp_{k,\ge s}(D):=\{E\in\Sym^k(\Gamma):r(D-E)\ge s\}
  =a_k^{-1}\bigl([D]-W_{d-k}^s(\Gamma)\bigr).
\end{equation}
We return to these loci under specialization in
Section~\ref{sec:connections}.

To extend special open sets to $\Sym^k(\Gamma)$, we examine the
directions in which a single chip moves.

\begin{definition}[Degree-$k$ special open set]
\label{def:higher-special}
Let $k\geq1$ and let $\Omega\subseteq\Sym^k(\Gamma)$ be a nonempty connected
open set.  For $F\in\Sym^{k-1}(\Gamma)$, define its \emph{marked-chip slice}
by
\[
  \Omega[F]:=\{p\in\Gamma:F+(p)\in\Omega\}.
\]
We call $\Omega$ a \emph{degree-$k$ special open set} if every connected
component of every nonempty slice $\Omega[F]$ is an ordinary special open set
on $\Gamma$ in the sense of Definition~\ref{def:special-open}.
\end{definition}

The definition does not require an ordering of the chips, since $F$
ranges over all effective divisors of degree $k-1$.  For $k=1$ the
only slice is $\Omega[0]=\Omega$.

\subsection{Specialness of obstruction chambers}

\begin{proposition}[Higher support decomposition]
\label{prop:higher-support-decomposition}
Let $D$ be any divisor and let $k\ge1$.  Every connected component of
$\cU_k(D)$ is a degree-$k$ special open set.
\end{proposition}

\begin{proof}
For $F\in\Sym^{k-1}(\Gamma)$, the support test
\eqref{eq:support-test} applied to $D-F$ gives
\begin{equation}\label{eq:higher-slice-identity}
  \cU_k(D)[F]=\Gamma\setminus\Supp(|D-F|).
\end{equation}
By the special-open support decomposition, its connected components are
special open sets \cite[Lemma~3.7]{Luo2011}; this includes the trivial
component $\Gamma$ when $|D-F|=\varnothing$.

Let $C$ be a component of $\cU_k(D)$, and let $V$ be a connected component of
$C[F]$.  Choose $p\in V$, and let $V'$ be the component of the full slice
$\cU_k(D)[F]$ containing $p$.  The map
\[
  \iota_F:\Gamma\longrightarrow\Sym^k(\Gamma),
  \qquad q\longmapsto F+(q),
\]
sends $V'$ to a connected subset of $\cU_k(D)$ meeting $C$.  Hence
$\iota_F(V')\subseteq C$, so $V'\subseteq C[F]$.  Since also $V\subseteq V'$
and both contain $p$, one has $V=V'$.  Thus every connected component of every
nonempty slice $C[F]$ is an ordinary special open set.
\end{proof}

\begin{example}[Sharpness on a rose]\label{ex:rose-chamber}
Let $\Gamma=C_1\vee\cdots\vee C_g$ be a rose with common vertex $v$
and arbitrary petal lengths.  Write $C_i^\circ=C_i\setminus\{v\}$.
For $1\le k\le g$ put $D=(2k-1)(v)$.  We claim that $r(D)=k-1$ and
that the chambers of $\cU_k(D)$ are indexed by the $k$-element subsets
of $\{1,\ldots,g\}$.

Using $v$ as origin identifies $\Pic^m(\Gamma)$ with the product of
the $g$ circle groups: a chip on $C_i$ contributes only to the $i$th
coordinate and, as it moves on $C_i$, takes every value there exactly
once.  Thus for $m\ge0$, a class of degree $m$ is effective exactly when
at most $m$ of its coordinates are nonzero.  Indeed, each nonzero
coordinate requires a chip on its petal; conversely, one such chip per
nonzero coordinate suffices, with the remaining chips placed at $v$.

For $E\in\Sym^k(\Gamma)$, the class $[D-E]$ has degree $k-1$ and
coordinates the negatives of those of $E$.  Hence it is ineffective
exactly when $E$ places one chip on each of $k$ distinct punctured petals.
For $F\in\Sym^{k-1}(\Gamma)$, the class $[D-F]$ has degree $k$ and at
most $k-1$ nonzero coordinates, so it is always effective.  This proves
the rank claim.  Moreover,
\[
  \cU_k(D)=\bigsqcup_{|S|=k}\Omega_S,\qquad
  \Omega_S=\Bigl\{\sum_{i\in S}(p_i):p_i\in C_i^\circ\Bigr\}
       \cong\prod_{i\in S} C_i^\circ .
\]
Each $\Omega_S$ is open and path-connected, and the other open sets in
the displayed union form its complement in $\cU_k(D)$.  Thus these are
precisely the $\binom{g}{k}$ connected components.  For $g>k$ the
first obstruction locus is already disconnected in degree $2k-1$.
For $k=g$ it consists of the single chamber $\prod_{i=1}^g C_i^\circ$.

For $2\le k<g$, compare $D$ with $D_0=(2k-2)(v)$.  For every effective
$F$ of degree $k-1$, the class $[D_0-F]$ has degree $k-1$ and at most
$k-1$ nonzero coordinates, so it is effective.  Hence
$k-1\le r(D_0)\le r(D)=k-1$.  By
Theorem~\ref{thm:intro-higher-degree}\ref{itm:interior-connectivity},
$\cU_k(D_0)$ is path-connected.  Adding $(v)$ therefore changes the
number of chambers from one to $\binom gk$ without changing the rank.

The bound in
Theorem~\ref{thm:intro-higher-degree}\ref{itm:sharp-chamber-bound}
is sharp for every $1\le k\le g$ when the graph varies.  On a fixed
graph with $m_\Gamma+k-1<g$, part~\ref{itm:finite-chamber-test}
gives a strictly smaller bound.
\end{example}

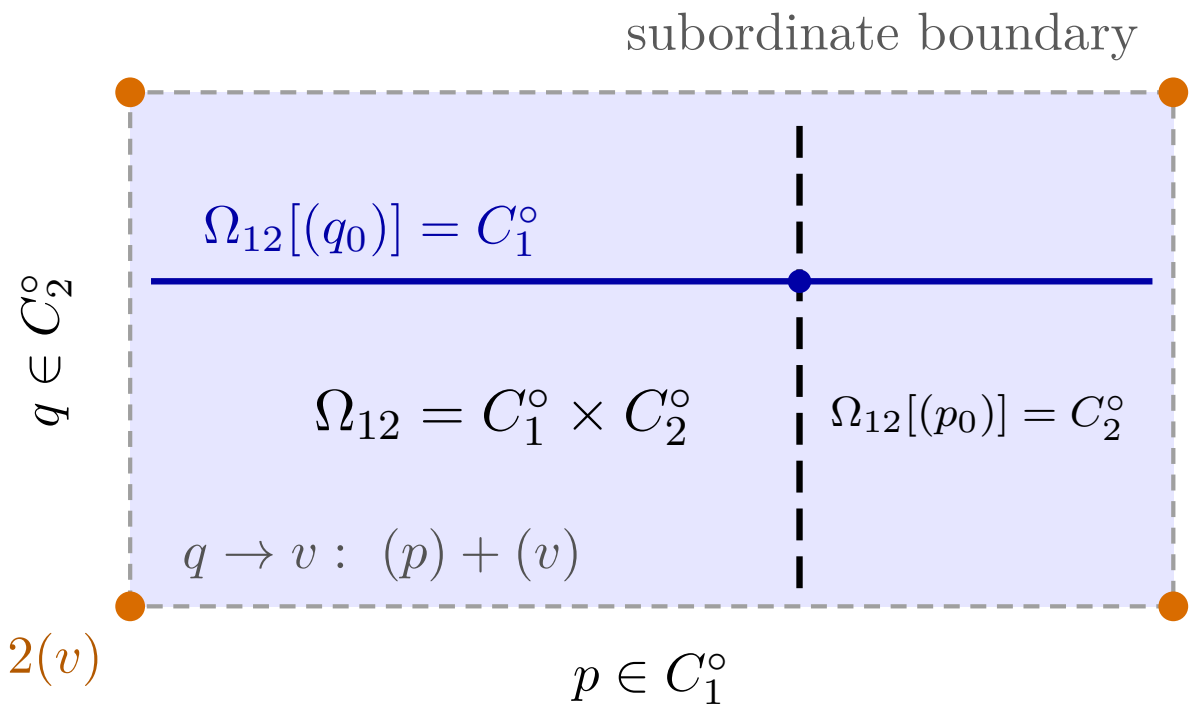
\begin{figure}[htbp]
\centering
\begin{tikzpicture}[
  x=1.15cm,
  y=1cm,
  >=Latex,
  every node/.style={font=\small}
]
  \fill[blue!10] (0,0) rectangle (6,3.4);
  \draw[gray!75,densely dashed,thick] (0,0) rectangle (6,3.4);

  \draw[blue!65!black,very thick]
    (0.12,2.15) -- (5.88,2.15);
  \draw[black,very thick,dash pattern=on 6pt off 3pt]
    (3.85,0.12) -- (3.85,3.28);
  \fill[blue!65!black] (3.85,2.15) circle (2.2pt);

  \node[font=\normalsize] at (2.15,1.25)
    {$\Omega_{12}=C_1^\circ\times C_2^\circ$};
  \node[blue!65!black,anchor=south west] at (0.3,2.18)
    {$\Omega_{12}[(q_0)]=C_1^\circ$};
  \node[anchor=west,font=\scriptsize,inner sep=1pt]
    at (3.99,1.25) {$\Omega_{12}[(p_0)]=C_2^\circ$};

  \node[anchor=north] at (3,-0.18) {$p\in C_1^\circ$};
  \node[rotate=90,anchor=south] at (-0.22,1.7) {$q\in C_2^\circ$};
  \node[anchor=south,gray!65!black] at (1.45,0.03)
    {$q\to v:\ (p)+(v)$};

  \foreach \x/\y in {0/0,6/0,0/3.4,6/3.4}
    \fill[orange!85!black] (\x,\y) circle (2.8pt);
  \node[orange!70!black,anchor=north east] at (-0.04,-0.04) {$2(v)$};
  \node[gray!70!black,anchor=south east] at (5.92,3.48)
    {subordinate boundary};
\end{tikzpicture}
\caption{A degree-two special open set in the three-petal rose.  The open
rectangle is displayed before its boundary identifications.  Fixing one chip
gives a horizontal or vertical marked-chip slice, each an ordinary special
open set.  The dashed edges consist of subordinate divisors, and the four
corners all represent $2(v)$.}
\label{fig:degree-two-slice}
\end{figure}

For $g=3$ and $k=2$, the three pairs of petals give three chambers.
Figure~\ref{fig:degree-two-slice} displays the marked-chip slices in one
of them, denoted $\Omega_{12}=\Omega_{\{1,2\}}$.

At the first obstruction degree $k=r(D)+1$, with $r(D)\ge0$, every
nonempty slice in \eqref{eq:higher-slice-identity} comes from a
rank-zero system.  Indeed, $|D-F|$ is nonempty by the definition of
rank, but a point in the slice is missed by $|D-F|$.

\subsection{A componentwise higher rank-determining criterion}

For a subset $A\subseteq\Gamma$, write
\[
  \Sym^k(A)=\{(a_1)+\cdots+(a_k):a_i\in A\}
  \subseteq\Sym^k(\Gamma).
\]

\begin{proposition}[Componentwise higher rank-determining criterion]
\label{prop:higher-rank-determining}
Let $A\subseteq\Gamma$ be nonempty and fix $k\geq1$.  Then the following are
equivalent.
\begin{enumerate}[label=\textup{(\roman*)}]
\item $A$ is a rank-determining set of $\Gamma$.
\item $\Sym^k(A)$ meets every nonempty degree-$k$ special open subset of
  $\Sym^k(\Gamma)$.
\end{enumerate}
\end{proposition}

\begin{proof}
Assume first that $A$ is rank-determining, and let $\Omega$ be a nonempty
degree-$k$ special open set.  Choose
\[
  E=(p_1)+\cdots+(p_k)\in\Omega.
\]
We replace its chips successively.  Suppose that the first $j-1$ chips have
already been replaced by $a_1,\ldots,a_{j-1}\in A$, while the current divisor
remains in $\Omega$.  Put
\[
  F_j=(a_1)+\cdots+(a_{j-1})+(p_{j+1})+\cdots+(p_k).
\]
The connected component of $\Omega[F_j]$ containing $p_j$ is a nonempty
special open set.  The special-open rank-determining criterion
\cite[Theorem~3.16]{Luo2011} says that it meets $A$; choose a point $a_j$ in
the intersection.  Then $F_j+(a_j)$ still belongs to $\Omega$.  After $k$
steps we obtain an element of $\Omega\cap\Sym^k(A)$.

Conversely, suppose that $\Sym^k(A)$ meets every nonempty degree-$k$ special
open set.  Let $U\subseteq\Gamma$ be a nonempty special open set.  The open set
$\Sym^k(U)$ is nonempty and connected.  For every
$F\in\Sym^{k-1}(\Gamma)$, its slice is $U$ when $F\in\Sym^{k-1}(U)$ and is
empty otherwise.  Hence $\Sym^k(U)$ is degree-$k$ special.  By hypothesis it
contains a divisor supported on $A$, so $A\cap U\neq\varnothing$.  The
special-open criterion \cite[Theorem~3.16]{Luo2011} now implies that $A$ is
rank-determining.
\end{proof}

For a finite rank-determining set $A$, the usual rank test is
\begin{equation}\label{eq:finite-rank-test}
  r(D)<k
  \quad\Longleftrightarrow\quad
  \cU_k(D)\cap\Sym^k(A)\ne\varnothing.
\end{equation}
The preceding proposition locates such a test in each chamber.
For fixed $D$ and $k$ in positive genus, we can also find $g$ points
whose multisets meet every chamber, even if the points do not form a
rank-determining set.

\begin{corollary}[Finite chamber bound]
\label{cor:finite-chamber-bound}
Let $D$ be any divisor, let $k\geq1$, and let $A\subseteq\Gamma$ be a finite
rank-determining set.  Then every connected component of $\cU_k(D)$ meets
$\Sym^k(A)$, and
\[
  \#\pi_0\bigl(\cU_k(D)\bigr)
  \leq |\Sym^k(A)|
  =\binom{|A|+k-1}{k}.
\]
If $g\geq1$, then
\begin{equation}\label{eq:universal-chamber-bound}
  \#\pi_0\bigl(\cU_k(D)\bigr)\leq\binom{g+k-1}{k}.
\end{equation}
\end{corollary}

\begin{proof}
Proposition~\ref{prop:higher-support-decomposition} and
Proposition~\ref{prop:higher-rank-determining} show that each obstruction chamber
meets $\Sym^k(A)$.  Distinct chambers are disjoint, so their number is at most
the cardinality of this finite set, which is the number of size-$k$ multisets
drawn from $A$.

For the second bound, fix a spanning tree of a loopless model of
$\Gamma$, and let $e_1,\ldots,e_g$ be the edges outside this tree.  Put
$B=e_1^\circ\times\cdots\times e_g^\circ$.  For a chamber $C$ and a
tuple of nonnegative integers $\mathbf n=(n_1,\ldots,n_g)$ with
$\sum_i n_i=k$, the set
\[
  B_{\mathbf n,C}
  =\bigl\{\mathbf x\in B:\textstyle\sum_i n_i(x_i)\in C\bigr\}
\]
is open in $B$.  There are only finitely many such sets by
Proposition~\ref{prop:finite-polyhedrality}.  Their relative boundaries
are closed and nowhere dense.  Choose $\mathbf x$ outside their union.
We show that the multisets on these $g$ points meet every chamber.

Orient $e_1$ and adjoin a point $x_1^\epsilon$ at distance $\epsilon$
beyond $x_1$, still inside $e_1$.  The $g+1$ points
$x_1,x_1^\epsilon,x_2,\ldots,x_g$ are rank-determining: subdivide at
$x_1$ and extend the tree along $e_1$ up to $x_1$.  Now $x_1$ lies on
the tree and there is one test point in each complementary open edge,
as in \cite[Remark~3.12]{Luo2011}.  Fix a chamber $C$.  For every
sufficiently small $\epsilon>0$ the first assertion gives a multiset
on these $g+1$ points lying in $C$.  Along a sequence $\epsilon\to0$
its multiplicities are constant.  If the first two multiplicities are
$m,m'$ with $m+m'>0$, slide these chips linearly to the single position
at distance $m'\epsilon/(m+m')$ beyond $x_1$.  The Abel map is affine
along the edge and the sum of positions stays constant throughout the
slide.  The path therefore stays in the same Abel fiber and in $C$.
If $m=m'=0$, no slide is needed.

With $n_1=m+m'$ and the other multiplicities unchanged, this puts
$\mathbf x$ in $\overline{B_{\mathbf n,C}}$ (closure in $B$).  By the
choice of $\mathbf x$, it already belongs to $B_{\mathbf n,C}$.  The
$\binom{g+k-1}{k}$ multisets on its coordinates thus suffice for all
chambers.  The tuple may depend on $D$ and $k$; no rank-determining
property of the $g$ points alone is being asserted.
\end{proof}

For rational edge lengths and rational chip positions in $D$,
Proposition~\ref{prop:finite-polyhedrality} gives a way to group the
failed tests into chambers.  Project the incidence polyhedra to
$\Sym^k(\Gamma)$, subdivide along their images and compute the
components of the complement.  The tests on a finite rank-determining
set meet all these components.  Anchor divisors give a method for
computing the cells of $|D|$ \cite{Lin2018}.  On chains of loops one
can also use displacement tableaux to describe the Brill--Noether
loci in \eqref{eq:nested-support-abel-jacobi} \cite{Pflueger2017}.

\subsection{Marked-chip boundary forks}
\label{subsec:boundary-forks}

The same slices that allow us to move a chip onto $A$ also describe
how a chamber approaches the higher support.  Write
$F+V=\{F+(x):x\in V\}$ for $V\subseteq\Gamma$.

\begin{proposition}[Marked-chip boundary fork]
\label{prop:marked-chip-boundary-fork}
Let $C$ be a connected component of $\cU_k(D)$, and suppose
$F+(p)\in C$ with $F\in\Sym^{k-1}(\Gamma)$.  Let $V$ be the connected
component of $C[F]$ containing $p$.  Then $V$ is a special open set and
\[
  F+V\subseteq C.
\]
For every connected component $X$ of $\Gamma\setminus V$, there is a point
$q\in\partial X$ such that
\[
  \outdeg_X(q)\geq2,
  \qquad
  F+(q)\in\overline C\cap\Supp_k(|D|).
\]
The tangent directions counted by $\outdeg_X(q)$ give at least two distinct
one-chip germs in $F+V$ approaching $F+(q)$ from inside $C$.
\end{proposition}

\begin{proof}
The proof of Proposition~\ref{prop:higher-support-decomposition} shows that $V$ is
the connected component of
\[
  \Gamma\setminus\Supp(|D-F|)
\]
containing $p$, and that $F+V\subseteq C$.  Since $V$ is special, every
component $X$ of its complement has a point $q\in\partial X$ with
$\outdeg_X(q)\geq2$.  Every tangent direction at $q$ leaving $X$ immediately
enters $V$: otherwise a sufficiently short initial segment of that direction
would lie in $\Gamma\setminus V$ and would connect to $X$, contradicting the
maximality of the component $X$.  In particular, $q\in\partial V$.  Thus at
least two distinct paths in $V$ approach $q$.  After choosing the moving chip
in an ordered lift of $F+(q)$, the two graph directions give two different
paths in the ordered product.  Their images under $x\mapsto F+(x)$ remain
distinct for sufficiently small positive time, even if $F$ already contains
$q$.  They are therefore distinct one-chip germs in $C$ approaching $F+(q)$.

The set $\Supp(|D-F|)=\Supp_1(|D-F|)$ is closed, and $V$ is a component of its open
complement.  Hence $q\in\partial V$ belongs to $\Supp(|D-F|)$.  Equivalently,
$|D-F-(q)|\neq\varnothing$, so $F+(q)\in\Supp_k(|D|)$.  The approaching paths also
show that $F+(q)\in\overline C$.
\end{proof}

The two directions in Proposition~\ref{prop:marked-chip-boundary-fork}
belong to one fixed slice.  The assertion concerns components of
$\Gamma\setminus V$, not those of $\Sym^k(\Gamma)\setminus C$:
different components of a slice can belong to the same chamber.
Likewise, $F+(q)$ is covered by some member of $|D|$, not necessarily
by a specified representative.

\subsection{Rectangular obstructions and the signed Abel map}
\label{subsec:rectangular-obstructions}

A full one-chip slice of $\cU_k(D)$ may have several components,
as the three-circle example shows.  Completing a missed configuration
to a pair of divisors makes every nonempty one-chip slice connected.
It also brings the two degrees of the rank test into a common Picard
torus, where we can count chambers.

Fix integers $u,v\ge0$ and a divisor $D$ of degree $g-1+u-v$.
Riemann--Roch gives $r(D)-u=r(K-D)-v$, so the rank conditions
$r(D)\ge u$ and $r(K-D)\ge v$ are equivalent.  Recall that
\[
  \Phi_D(E,F)=[D-E+F],\qquad
  \cR_{u,v}(D)=\Phi_D^{-1}(O),\qquad
  O=\Pic^{g-1}(\Gamma)\setminus W_{g-1}.
\]
The passage from one divisor to a pair uses the following form of the
completion argument in \cite[proof of Corollary~2.5, (5)]{HladkyKralNorine2013}.

\begin{lemma}[Completing an ineffective class]\label{lem:ineffective-completion}
Let $H$ be a divisor of degree $m\le g-1$.  Then $|H|=\varnothing$ if
and only if there is an effective divisor $F$ of degree $g-1-m$ such
that $|H+F|=\varnothing$.
\end{lemma}

\begin{proof}
If $|H|$ is nonempty, adding $F$ preserves effectivity.  Conversely,
if $r(H)=-1$, Riemann--Roch gives $r(K-H)=g-2-m$.  The definition of
rank supplies an effective $F$ of degree $g-1-m$ with
$|K-H-F|=\varnothing$; this includes $F=0$ if $m=g-1$.  Since $H+F$
has degree $g-1$, Riemann--Roch gives $r(H+F)=r(K-H-F)=-1$.
\end{proof}

Since $\deg(D-E)=g-1-v$, the lemma gives
\[
  \operatorname{pr}_1\bigl(\cR_{u,v}(D)\bigr)=\cU_u(D).
\]
In degree $g-1$, Riemann--Roch gives $r(D-E+F)=r(K-D-F+E)$.
Swapping the factors thus identifies $\cR_{u,v}(D)$ with
$\cR_{v,u}(K-D)$, and the second projection has image $\cU_v(K-D)$.
These identities include $u=0$ or $v=0$.

We next examine one-chip slices in both factors.  Let $C$ be a
connected component of $\cR_{u,v}(D)$.  If $u\geq1$, fix
$\widehat E\in\Sym^{u-1}(\Gamma)$ and $F\in\Sym^v(\Gamma)$ and put
\[
  C_E[\widehat E,F]
  :=\{p\in\Gamma:(\widehat E+(p),F)\in C\}.
\]
If $v\geq1$, fix $E\in\Sym^u(\Gamma)$ and
$\widehat F\in\Sym^{v-1}(\Gamma)$ and put
\[
  C_F[E,\widehat F]
  :=\{q\in\Gamma:(E,\widehat F+(q))\in C\}.
\]
Replacing $C$ by $\cR_{u,v}(D)$ in either definition gives the
corresponding full slice.

\begin{proposition}[Two-sided special slices]
\label{prop:rectangular-slices}
Every nonempty full one-chip slice in either factor is an ordinary special
open set in $\Gamma$.  Each chamber slice $C_E[\widehat E,F]$ or
$C_F[E,\widehat F]$ is either empty or equal to the corresponding full slice.
\end{proposition}

\begin{proof}
For fixed $F$ and $u\geq1$, the allowed $E$ form $\cU_u(D+F)$ by
definition.  For fixed $E$ and $v\geq1$, the allowed $F$ form
$\cU_v(K-D+E)$: the residual divisors $D-E+F$ and $K-D+E-F$ both
have degree $g-1$, so Riemann--Roch gives them equal rank.  In either
factor the full one-chip slice is
\[
  \{p\in\Gamma:|H-(p)|=\varnothing\}=\Gamma\setminus\Supp(|H|),
\]
where $H=D-\widehat E+F$ in the first factor and $H=K-D+E-\widehat F$
in the second.  In both cases $\deg H=g$.

Suppose the slice contains $p$.  Riemann--Roch gives
$r(H)=1+r(K-H)\geq0$, while $|H-(p)|=\varnothing$ rules out positive
rank.  Thus $r(H)=0$.  If $g\geq1$,
Theorem~\ref{thm:intro-higher-degree}\ref{itm:degree-one} shows that
$\Gamma\setminus\Supp(|H|)$ is a nonempty special open set.  If $g=0$,
then $|H|=\{0\}$ and the slice is $\Gamma$, which is special by definition.

Inserting the moving chip maps the full slice continuously into
$\cR_{u,v}(D)$.  When nonempty, the full slice is connected, so its image
lies in a single chamber.  For those fixed chips the slice of that chamber
equals the full slice, and the slice of every other chamber is empty.
\end{proof}

We now study the inverse image of an arbitrary connected open set
under the signed Abel map.  Only the application to rectangular
chambers requires the complement of theta.  The distinction between $u+v>g$ and $u+v=g$ comes
from the fibers of the corresponding algebraic map: in the first
case they are connected, while in the second a general fiber is
finite and meets the lift of every component.

\begin{proposition}[The signed Abel map over a connected open set]
\label{prop:signed-abel-open}
Let $V\subseteq\Pic^{g-1}(\Gamma)$ be nonempty, open, and connected.
If $u+v>g$, then $\Phi_D^{-1}(V)$ is nonempty and path-connected.
If $u+v=g$, then
\[
  1\le\#\pi_0\bigl(\Phi_D^{-1}(V)\bigr)\le\binom gu,
\]
and each component maps onto $V$.
\end{proposition}

\begin{proof}
For $g=0$ the target is a point and the source is path-connected.
Suppose $g\ge1$.
Work over a complete algebraically closed non-Archimedean field
$\mathbb K$ of equicharacteristic zero with value group $\mathbb R$
and a coefficient field, for example the Hahn field
$\mathbb C((t^{\mathbb R}))$.
Realize $\Gamma$ as the skeleton of a smooth proper curve $X$ by
choosing rational residue curves at all vertices
\cite[Theorem~3.24]{AminiBakerBrugalleRabinoff2015}.  Thus $X$ has
genus $g$ and is totally degenerate.  Points of $\Gamma$ lift to
$\mathbb K$-points of $X$ since their distances belong to the value
group; in particular, we may lift $D$ point by point to $\widetilde D$.
The semistable model admits a section by properness.  No equality
of algebraic and tropical ranks is required.  Write
$X_j=\Sym^j(X)$ and form the proper map
\[
 f:X_u\times X_v\longrightarrow\Pic^{g-1}(X),\qquad
 (P,Q)\longmapsto[\widetilde D-P+Q].
\]

\smallskip\noindent
\emph{The algebraic fibers.}
First let $u+v=g$.  Then $f$ is dominant and generically finite of
degree $\binom gu$.  To see this, descend the curve, the map, and a
base point to a finitely generated field and embed it in $\mathbb C$.
The ordered Abel map on $X^g$ has degree $g!$: a general degree-$g$
class has a unique effective representative with $g$ distinct points.
After identifying the Picard varieties with the Jacobian $J$, the
ordered signed map differs by a translation and by inversion on $u$
of the Abel curves before summation.  Inversion acts by $-1$ on
$H_1(J,\mathbb Z)$ and hence by $+1$ on
$H_2(J,\mathbb Z)=\bigwedge^2 H_1(J,\mathbb Z)$.  Thus it preserves
the fundamental class of each Abel curve.  Pushing the exterior
product of these classes forward under addition gives the same
nonzero multiple $g![J]$ for both maps
(cf.~\cite[Lemma~3.8]{FarkasMustataPopa2003}).  Passing to the two
symmetric powers divides the degree by $u!v!$.

Now suppose $u+v>g$.  Fixing $u+v-g$ of the points reduces surjectivity
to the preceding case.  We claim that every geometric fiber of $f$
is connected.  If either index is zero, these fibers are complete
linear systems, hence projective spaces.  Otherwise, after choosing
$x_0\in X$, each fiber is a fiber product over $J$ of the Abel map
$X_u\to J$ with a translate of $X_v\to J$.  We check the hypotheses
of Debarre's connectedness theorem
\cite[Sections~1.8--1.9 and Theorem~4.5]{Debarre1995}.

Both sources are smooth and irreducible.  The first Abel map is
minimal: a lift through an isogeny $J'\to J$ would restrict along
$x\mapsto (x)+(u-1)(x_0)$ to a lift of the Abel curve.  Normalizing
the lift to send $x_0$ to zero, the universal property of $J$ gives
a homomorphism $J\to J'$ splitting the isogeny.  The two abelian
varieties have equal dimension, so the isogeny is an isomorphism.

For each quotient of $J$ by a proper abelian subvariety, let $h>0$
be the quotient dimension.  The image of $X_j$ in the quotient has
dimension $\min(j,h)$.  Indeed the image of the based Abel curve
contains zero and generates the quotient.  If adding this curve to an
iterated sum does not raise the dimension, the two irreducible closed
sums coincide.  The earlier sum is then invariant under translation
by every point of the curve, so it is the whole quotient.  Hence
\[
  \min(u,h)+\min(v,h)>h
\]
since $u,v>0$ and $u+v>g\ge h$.  This is the strict filling condition,
unchanged by translation.  Debarre's theorem applies over any
algebraically closed extension and proves the claim.

\smallskip\noindent
\emph{Passage to the skeleton.}
Let $\tau:\Pic^{g-1}(X)^{\mathrm{an}}\to\Pic^{g-1}(\Gamma)$ be
tropicalization and put $\Omega=\tau^{-1}(V)$.  This is a connected
smooth analytic open.  Indeed, after translating to the Jacobian,
$\tau$ is induced by tropicalization of a split analytic torus modulo
the period lattice, since $X$ is totally degenerate
\cite[Theorem~2.11 and Sections~4 and~6.5]{BakerRabinoff2015}.
The continuous section given by the Gauss norms is equivariant for
period translations and descends to the quotient.  Each fiber of
$\tau$ is the image of the connected affinoid torus over any one lift
of the given tropical point.  Over $V$ these fibers all meet the
connected image of the section.

On $(X^{u+v})^{\mathrm{an}}$, compose each coordinate projection
with the retraction $X^{\mathrm{an}}\to\Gamma$.  Forgetting the order
within the first $u$ and the last $v$ coordinates gives a continuous
map invariant under $\mathfrak S_u\times\mathfrak S_v$.  Analytification
commutes with this finite quotient \cite[Theorem~6.1]{Shen2020}, so
the map descends to
\[
  \lambda:(X_u\times X_v)^{\mathrm{an}}
  \longrightarrow\Sym^u(\Gamma)\times\Sym^v(\Gamma).
\]
Identify the two Picard spaces with their respective Jacobians by
subtracting a fixed divisor of degree $g-1$ on $X$ and its specialization
on $\Gamma$.  On the dense set of $\mathbb K$-points, compatibility of
specialization with the Abel map \cite[Theorem~2.11]{BakerRabinoff2015}
gives $\Phi_D\circ\lambda=\tau\circ f^{\mathrm{an}}$.
The identity extends by continuity.
Thus for $Y=(f^{\mathrm{an}})^{-1}(\Omega)$ we have
$\lambda(Y)=\Phi_D^{-1}(V)$, since every pair lifts chip by chip to
a $\mathbb K$-point.

The restriction $f^{\mathrm{an}}:Y\to\Omega$ is a proper surjection
in both cases.  For $u+v>g$, its fiber over an analytic point is the
analytification of the algebraic fiber over the completed residue
field.  The latter is geometrically connected by the preceding
argument, so its analytification is connected
\cite[Theorem~3.4.8(iii)]{Berkovich1990}.  A closed
surjection with connected fibers over a connected space has connected
source: a separation would descend to a separation of the base.  Thus
$Y$ and its image $\Phi_D^{-1}(V)$ are connected.  The latter is open
in a locally path-connected space, so it is path-connected.

Suppose now that $u+v=g$.  Since the characteristic is zero, $f$ is
finite \'etale of degree $N=\binom gu$ over a dense Zariski open
$U\subseteq\Pic^{g-1}(X)$.  The analytification of the irreducible
source $X_u\times X_v$ is irreducible
\cite[Proposition~2.7.16]{Ducros2018}.  Hence $(f^{-1}(U))^{\mathrm{an}}$
is dense in the analytic topology \cite[Lemma~1.5.12]{Ducros2018}.

Let $C$ be a component of $\Phi_D^{-1}(V)$.  It is open and closed
there, so $Y_C=\lambda^{-1}(C)$ is nonempty, open and closed in $Y$.
In particular, $Y_C$ is proper over $\Omega$.  Its image is the
support of the direct image of its structure sheaf, hence a closed
analytic subset of $\Omega$ by Kiehl's theorem
\cite[Section~1.3.23]{Ducros2018}.  On the other hand, $Y_C$ is open
in the entire analytic source and thus meets $(f^{-1}(U))^{\mathrm{an}}$.
Since finite \'etale maps are open
\cite[Corollary~4.3.2]{Ducros2018}, the image of $Y_C$ has nonempty
interior.  The connected smooth space $\Omega$ is normal, hence
irreducible \cite[Proposition~5.14]{Ducros2009}.  A proper closed
analytic subset of an irreducible space has empty interior
\cite[Lemma~1.5.12]{Ducros2018}.  Thus $f^{\mathrm{an}}(Y_C)=\Omega$
and $\Phi_D(C)=\tau(\Omega)=V$.

Since $Y$ is nonempty and open, the density above gives a point
$\eta\in\Omega\cap U^{\mathrm{an}}$.  The fiber at any such $\eta$
is the Berkovich spectrum of a finite \'etale
$\mathcal H(\eta)$-algebra of dimension $N$.  This algebra is a product
of at most $N$ finite field extensions, each contributing one analytic
point.  The fiber meets every $Y_C$, and these sets are pairwise
disjoint.  Hence $\Phi_D^{-1}(V)=\lambda(Y)$ has at least one and at
most $N$ components.
\end{proof}

\begin{proof}[Proof of Theorem~\ref{thm:intro-rectangular}]
The effective locus $W_{g-1}$ is closed and polyhedral.  Thus
$\Phi_D^{-1}(O)$ is open.  On each product cell of the two symmetric
powers the map lifts to an affine map to the universal cover of the
torus.  The image of the closed cell is bounded and meets only finitely
many cells of the periodic subdivision adapted to $W_{g-1}$.  Taking
inverse images and passing to a common refinement gives the claimed
finite polyhedral description.  Proposition~\ref{prop:rectangular-slices}
gives the assertion about slices.

The projection identities following Lemma~\ref{lem:ineffective-completion}
give nonemptiness exactly when $\cU_u(D)\ne\varnothing$, that is,
$r(D)<u$.  The same argument gives the factor-swap homeomorphism.

Fix a finite rank-determining set $A$ and a pair $(E,F)$ in a
component $C$.  Mark one chip of $E$, keeping all other chips fixed.
Its full slice is special and coincides with its slice in $C$ by
Proposition~\ref{prop:rectangular-slices}.  By the ordinary
rank-determining criterion the slice meets $A$.  Replace the marked
chip by such a point, and repeat for each remaining chip of $E$ and
then of $F$, with repetitions allowed.  All pairs stay in $C$, and
the last lies in $\Sym^u(A)\times\Sym^v(A)$.  A degree-zero factor
requires no replacements.  Counting these pairs for $|A|=m_\Gamma$ gives the
bound in part~\ref{itm:rectangular-test}.

Finally, $O$ is nonempty and connected.  For $g=0$ it is a point.
For $g\ge1$, up to translation, the inverse image of $W_{g-1}$ in the
universal cover is the union of the boundaries of the Voronoi cells
of the period lattice
\cite[Section~5.2 and Corollary~8.6]{MikhalkinZharkov2008}.
The interiors are convex, pairwise disjoint lattice translates, so
the interior of one cell maps homeomorphically onto $O$.  Apply
Proposition~\ref{prop:signed-abel-open} with $V=O$ to obtain
parts~\ref{itm:rectangular-connected} and~\ref{itm:rectangular-critical}.
\end{proof}

\subsection{Projection to ordinary obstruction chambers}
\label{subsec:connectivity-range}

\begin{proposition}[Chamber count under projection]
\label{prop:first-disconnection-bound}
Let $k\ge1$, $d=\deg D\le g+k-1$, and $v=g+k-1-d$.  Projection induces
a surjection
\[
  \pi_0\bigl(\cR_{k,v}(D)\bigr)\longrightarrow
  \pi_0\bigl(\cU_k(D)\bigr).
\]
If $d\le2k-2$, then $\cU_k(D)$ is nonempty and path-connected.
If $d=2k-1$, then
\[
  1\le\#\pi_0\bigl(\cU_k(D)\bigr)\le\binom gk.
\]
\end{proposition}

\begin{proof}
The first projection is continuous and surjective by
Lemma~\ref{lem:ineffective-completion}, so every component of
$\cU_k(D)$ contains the image of a rectangular chamber.  The identity
$k+v=g+2k-1-d$ gives the two cases by
Theorem~\ref{thm:intro-rectangular}\ref{itm:rectangular-connected}
and~\ref{itm:rectangular-critical}, respectively, with $v=g-k$
in the second case.
\end{proof}

\begin{proof}[Proof of Theorem~\ref{thm:intro-higher-degree}]
Part~\ref{itm:special-chambers} is Proposition~\ref{prop:higher-support-decomposition}.
For part~\ref{itm:finite-chamber-test}, Corollary~\ref{cor:finite-chamber-bound}
gives the intersection assertion for every finite rank-determining set.
Apply its first bound to a set of cardinality $m_\Gamma$ and take the smaller
of that bound and \eqref{eq:universal-chamber-bound}.  Since
$n\mapsto\binom{n+k-1}{k}$ is increasing for $n\geq1$, this gives the stated bound.
Part~\ref{itm:degree-one} was proved in Section~\ref{sec:path-proof}.

Parts~\ref{itm:interior-connectivity} and~\ref{itm:sharp-chamber-bound}
follow from Proposition~\ref{prop:first-disconnection-bound}.
For part~\ref{itm:high-connectivity} let $k\ge g$.  If $d=\deg D\ge g+k$,
every $D-E$ with $\deg E=k$ is effective up to equivalence by
Riemann--Roch.  Otherwise $d\le g+k-1\le2k-1$.  The preceding
proposition gives nonemptiness and path-connectedness for $d<2k-1$.
Equality requires $k=g$, and the bound $\binom gg=1$ gives
connectedness.  The open set $\cU_k(D)$ is then path-connected as well.
\end{proof}

\begin{corollary}[First obstruction chambers]
\label{cor:first-obstruction-chambers}
Let $D$ be an effective divisor of rank $r\geq0$.  Then
\[
  \Sym^{r+1}(\Gamma)\setminus\Supp_{r+1}(|D|)
\]
is nonempty and has finitely many connected components.  Every component is a
degree-$(r+1)$ special open set.  If $g\geq1$, then
\[
  \#\pi_0\bigl(\cU_{r+1}(D)\bigr)
  \leq\binom{g+r}{r+1}.
\]
This locus is path-connected if $r+1\ge g$ or if $r\ge1$ and $\deg D=2r$.
If $r=0$ and $\deg D=g\geq1$, it is a nonempty special open set in $\Gamma$.
\end{corollary}

\begin{proof}
Nonemptiness is equation~\eqref{eq:first-obstruction-degree}.  The specialness
of every component follows from
Proposition~\ref{prop:higher-support-decomposition}, and the bound is
Corollary~\ref{cor:finite-chamber-bound} with $k=r+1$.  For $g=0$, the
nonempty obstruction locus is the whole symmetric product, which is
path-connected.  For $r+1\ge g\ge1$,
path-connectedness follows from Theorem~\ref{thm:intro-higher-degree}\ref{itm:high-connectivity}
and nonemptiness.  If $r\ge1$ and $r+1<g$, the degree $2r=2k-2$ is
covered by part~\ref{itm:interior-connectivity}.  The rank-zero case in divisor degree $g$
is part~\ref{itm:degree-one}.
\end{proof}

\paragraph{Three test degrees.}\label{subsec:binomial-cases}
In positive genus, Theorem~\ref{thm:intro-higher-degree} already bounds the number of chambers
by $\binom{g}{k}$ for $k=1$ and $k=g$, in every divisor degree.  For
$k=g-1\ge2$ there is one additional degree to check, $\deg D=2g-2$.
In this case both effective loci are translates of the theta divisor.

We record a topological observation used here and in
Appendix~\ref{app:polyhedral-connectivity}.  For $d=\deg D$ we have
\[
  \cU_k(D)=a_k^{-1}(V),\qquad V=W_k\setminus\bigl([D]-W_{d-k}\bigr).
\]
If $V$ is nonempty and connected, then $\cU_k(D)$ is nonempty and
path-connected.  Indeed, the Abel map $a_k:\Sym^k(\Gamma)\to W_k$ is a
closed surjection by compactness.  Its fibers are complete linear systems
and are contractible by tropical convexity \cite[Section~5]{HaaseMusikerYu2012}.
Its restriction over $V$ is still closed: for closed
$H\subseteq\Sym^k(\Gamma)$ the image of $H\cap a_k^{-1}(V)$ is
$a_k(H)\cap V$.  A separation of $a_k^{-1}(V)$ would thus give a
separation of $V$, since a connected fiber cannot meet both sides.
Thus $\cU_k(D)$ is connected and, being open in the locally
path-connected symmetric product, is path-connected.

\begin{proposition}[Two translates of the theta divisor]
\label{prop:two-theta-chambers}
If $g\ge2$ and $\deg D=2g-2$, then $\cU_{g-1}(D)$ is empty if
and only if $D\sim K$, and is path-connected otherwise.
\end{proposition}

\begin{proof}
The locus is empty exactly when $r(D)\ge g-1$.  Since
$r(D)=g-1+r(K-D)$ and $\deg(K-D)=0$, this holds exactly when $D\sim K$.

Write $\Theta=W_{g-1}$.  The locus of obstructive classes in the
Picard torus is $\Theta\setminus([D]-\Theta)$.  Riemann--Roch in degree
$g-1$ gives $[K]-\Theta=\Theta$, so $[D]-\Theta$ is a translate of
$\Theta$.  As in the proof of Theorem~\ref{thm:intro-rectangular},
the complement of this translate lifts homeomorphically to the interior
$P^\circ$ of one closed Voronoi cell in the universal cover.  The locus
in question identifies with the walls of the other, translated tiling
inside $P^\circ$.  All its tiles are translates of $P$.

For any vector $t$, the set $\partial(P+t)\cap P^\circ$ is
path-connected if nonempty.  For $t=0$ it is empty.  Otherwise project
orthogonally onto $t^\perp$.  Above a point of the interior of the
projection of $P$, the two sections along the direction of $t$ are
intervals $[\alpha,\beta]$ and $[\alpha+|t|,\beta+|t|]$.  The only endpoint
of the second in the interior of the first is $\alpha+|t|$, and it occurs
exactly when $\beta-\alpha>|t|$.  Thus the set is the graph of the entering endpoint
over the projection of $P^\circ\cap(P+t)^\circ$.  This projection is
convex, and the endpoint is continuous there since $P$ is a convex
polytope.

The tiles of the other tiling whose interiors meet $P^\circ$ are
connected by facet adjacencies inside $P^\circ$: join interior points
by a polygonal path in $P^\circ$ avoiding faces of codimension at least
two and crossing facets transversely.  At each crossing the two boundary
pieces share a point.  If there are walls inside $P^\circ$, every such
tile contributes a nonempty boundary piece; otherwise that tile would
contain all of $P^\circ$ and there would be no walls there.  The union
of the pieces is therefore path-connected whenever nonempty.  The
observation above passes this conclusion to $\cU_{g-1}(D)$.
\end{proof}

\begin{corollary}\label{cor:binomial-range}
Let $D$ be any divisor on a metric graph of genus $g\geq1$.  For each
positive integer $k$ among $1,g-1,g$,
\[
  \#\pi_0\bigl(\cU_k(D)\bigr)\leq\binom{g}{k}.
\]
If $g\le3$, this holds for every $1\le k\le g$.
\end{corollary}

\begin{proof}
For $k=1$ use \eqref{eq:universal-chamber-bound}; for $k=g$ use
Theorem~\ref{thm:intro-higher-degree}\ref{itm:high-connectivity}.  For $k=g-1\ge2$,
part~\ref{itm:interior-connectivity} covers $\deg D\le 2g-4$,
part~\ref{itm:sharp-chamber-bound} covers $\deg D=2g-3$, and
Proposition~\ref{prop:two-theta-chambers} covers $\deg D=2g-2$.
In larger degree every $D-E$ has degree at least $g$ and is effective
up to equivalence.  These test degrees exhaust $1\le k\le g$ when
$g\le3$.
\end{proof}

\subsection{Rectangular chambers and finite theta covers}
\label{subsec:theta-covers}

We first return to the rose to see how the bound for the signed
Abel map is attained.  We then fix the test pairs and vary the
divisor class, obtaining a finite cover of the complement of a
Brill--Noether locus.

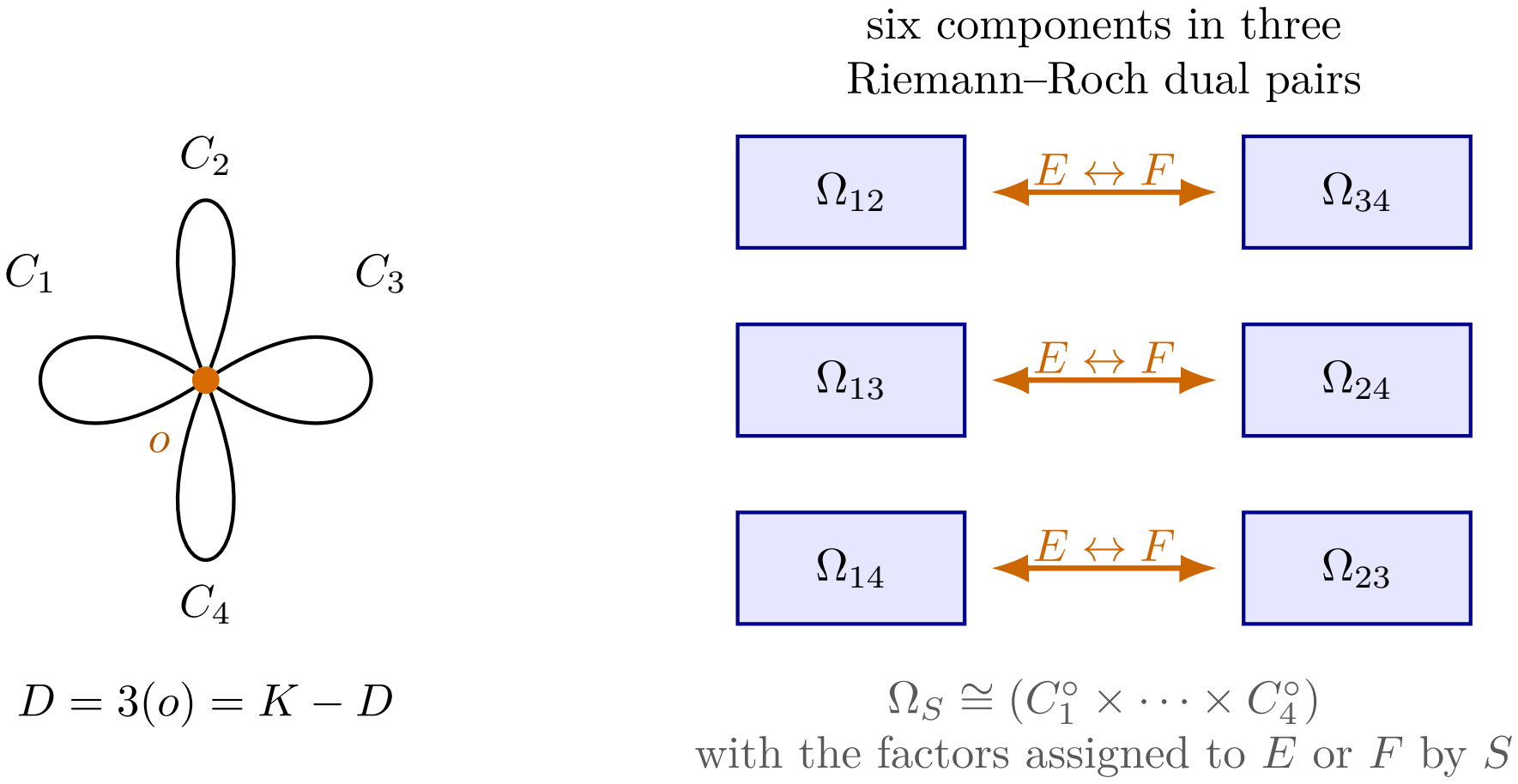
\begin{figure}[htbp]
\centering
\begin{tikzpicture}[
  x=1cm,
  y=1cm,
  >=Latex,
  every node/.style={font=\small}
]
  \coordinate (o) at (0,0);
  \draw[thick] (o) .. controls (-1.7,1.15) and (-1.7,-1.15) .. (o);
  \draw[thick] (o) .. controls (-0.75,1.85) and (0.75,1.85) .. (o);
  \draw[thick] (o) .. controls (1.7,1.15) and (1.7,-1.15) .. (o);
  \draw[thick] (o) .. controls (-0.75,-1.85) and (0.75,-1.85) .. (o);
  \fill[orange!85!black] (o) circle (3pt);
  \node[orange!70!black,anchor=center] at (-0.36,-0.48) {$o$};
  \node at (-1.35,0.82) {$C_1$};
  \node at (0,1.73) {$C_2$};
  \node at (1.35,0.82) {$C_3$};
  \node at (0,-1.73) {$C_4$};
  \node at (0,-2.5) {$D=3(o)=K-D$};

  \foreach \y/\leftlab/\rightlab in {
      1.45/{\Omega_{12}}/{\Omega_{34}},
      0/{\Omega_{13}}/{\Omega_{24}},
      -1.45/{\Omega_{14}}/{\Omega_{23}}
    } {
      \fill[blue!10] (4.1,\y-0.43) rectangle (5.85,\y+0.43);
      \draw[blue!55!black,thick] (4.1,\y-0.43) rectangle (5.85,\y+0.43);
      \node at (4.975,\y) {$\leftlab$};
      \fill[blue!10] (8.0,\y-0.43) rectangle (9.75,\y+0.43);
      \draw[blue!55!black,thick] (8.0,\y-0.43) rectangle (9.75,\y+0.43);
      \node at (8.875,\y) {$\rightlab$};
      \draw[<->,very thick,orange!80!black]
        (6.05,\y) -- node[above,fill=white,inner sep=1pt] {$E\leftrightarrow F$}
        (7.8,\y);
    }
  \node[align=center] at (6.925,2.51)
    {six components in three\\Riemann--Roch dual pairs};
  \node[align=center,gray!70!black] at (6.925,-2.68)
    {$\Omega_S\cong(C_1^\circ\times\cdots\times C_4^\circ)$\\
     with the factors assigned to $E$ or $F$ by $S$};
\end{tikzpicture}
\caption{The rectangular obstruction locus for $D=3(o)$ on the four-petal
rose.  The six four-dimensional chambers are represented by boxes.  Since
$K-D=D$, swapping the two divisor factors pairs chambers indexed by
complementary two-element subsets.}
\label{fig:four-petal-rectangular}
\end{figure}

\begin{example}[The critical count on a rose]
\label{ex:four-petal-rectangular}
Let $g\ge1$, $u+v=g$, and let $\Gamma$ be the union of $g$ circles
$C_i$ meeting at $o$.  Put $C_i^\circ=C_i\setminus\{o\}$ and
$D=(2u-1)(o)$, so that $\deg D=g-1+u-v$.
With base point $o$, the Jacobian is the product of the circle groups.
As in Example~\ref{ex:rose-chamber}, a class of degree $g-1$ lies in
$O$ exactly when all $g$ coordinates are nonzero.  In $[D-E+F]$ each
chip of $F$ contributes its position on its circle, and each chip of
$E$ contributes the inverse.  Since the pair has just $g$ chips, all
coordinates are nonzero exactly when there is one chip on each
punctured circle.  Thus
\begin{equation}\label{eq:four-petal-rectangular-components}
  \cR_{u,v}(D)=\bigsqcup_{|S|=u}\Omega_S,\qquad
  \Omega_S=\left\{\left(\sum_{i\in S}(p_i),\sum_{j\notin S}(p_j)\right):
                    p_i\in C_i^\circ\ \text{for all }i\right\}.
\end{equation}
The allocation $S$ is locally constant and each $\Omega_S$ is a
product of open intervals.  On it $\Phi_D$ is a homeomorphism onto
$O$, acting by inversion on the coordinates indexed by $S$.
This realizes the bound $\binom gu$ in
Theorem~\ref{thm:intro-rectangular}\ref{itm:rectangular-critical}
for every $u+v=g$.

For $g=4$ and $u=v=2$ we have $D=3(o)$ and $K=6(o)$.  The divisor $D$
has rank one: an inverse pair on any circle is equivalent to $2(o)$, whereas
two points on distinct punctured circles cannot be covered by $3(o)$.
Choose $x_i\in C_i^\circ$.  Then $A=\{o,x_1,x_2,x_3,x_4\}$ is the
vertex set of a loopless model, hence rank-determining
\cite[Theorem~1.5]{Luo2011}.  The choice $p_i=x_i$ in
\eqref{eq:four-petal-rectangular-components} gives a test pair on $A$
in each chamber.  Since $K-D=D$, swapping the factors pairs
$\Omega_S$ with $\Omega_{S^c}$ as in Figure~\ref{fig:four-petal-rectangular}.
\end{example}

Fix integers $u,v\ge0$, put $d=g-1+u-v$, and let $A$ be a finite
rank-determining set.  The proof of \cite[Proposition~3.7]{LimPaynePotashnik2012}
uses the finite intersection
\[
  W_d^u(\Gamma)=\bigcap_{E\in\Sym^u(A)}\bigl([E]+W_{d-u}\bigr).
\]
Applying rank determination also to the residual test replaces the
effective locus on the right by translates of $W_{g-1}$.  This gives a
cover of the complement with a fixed family of open sets indexed by
$E\in\Sym^u(A)$ and $F\in\Sym^v(A)$.  Define
\[
  \mathcal O_{E,F}
  :=\{[D]\in\Pic^d(\Gamma):[D-E+F]\notin W_{g-1}\}.
\]
In positive genus, $W_{g-1}$ is a translate of the tropical theta divisor
\cite[Corollary~8.6]{MikhalkinZharkov2008}, so each $\mathcal O_{E,F}$ is an
affine translate of its complement.
For a vertex-avoiding class on a generic chain of loops,
\cite[Proposition~2.7]{CartwrightJensenPayne2015} selects translates of
the form $W_{g-1}+[E-F]$ whose intersection describes the Brill--Noether
locus near that class.  In the following set-theoretic formula the
family is fixed by $A$ and the equality holds on all of $\Pic^d(\Gamma)$.

\begin{corollary}[Finite theta-cover criterion]
\label{cor:finite-theta-cover}
For every finite rank-determining set $A$,
\begin{equation}\label{eq:finite-theta-cover}
  \Pic^d(\Gamma)\setminus W_d^u(\Gamma)
  =\bigcup_{\substack{E\in\Sym^u(A)\\
                       F\in\Sym^v(A)}}\mathcal O_{E,F}.
\end{equation}
Consequently,
\[
  W_d^u(\Gamma)=\varnothing
  \quad\Longleftrightarrow\quad
  \{\mathcal O_{E,F}\}_{E,F}
  \text{ covers }\Pic^d(\Gamma).
\]
\end{corollary}

\begin{proof}
Theorem~\ref{thm:intro-rectangular} gives the equality, with a test
pair in every chamber.  For the set-theoretic equality alone, rank
determination gives $r(D)\ge u$ exactly
when $|D-E|\ne\varnothing$ for every $E\in\Sym^u(A)$.  For such an
$E$, put $H=D-E$, of degree $g-1-v$.  Riemann--Roch gives
$r(H)=r(K-H)-v$, so $|H|\ne\varnothing$ exactly when $r(K-H)\ge v$.
Testing the latter on $A$ amounts to requiring $|K-H-F|\ne\varnothing$
for every $F\in\Sym^v(A)$.  In degree $g-1$ this is equivalent
by Riemann--Roch to $|H+F|\ne\varnothing$ for every such $F$.
Taking complements gives \eqref{eq:finite-theta-cover}.
\end{proof}

For finite graphs with real divisors, covering radii of polytopes
also arise in Brill--Noether existence criteria \cite{Manjunath2022}
and asymptotic results near the half-canonical degree
\cite{Manjunath2026}.  Here the covering problem takes place in the
Picard torus of a single metric graph.

For a fixed rank $r\ge0$, apply the criterion with
\[
  u=r,\qquad v=\left\lfloor\frac{g}{r+1}\right\rfloor,
  \qquad
  d=g-1+u-v=g-1+r-\left\lfloor\frac{g}{r+1}\right\rfloor.
\]
Then
\[
  \rho(g,r,d)=g-(r+1)(g-d+r)=g-(u+1)(v+1)<0.
\]
For fixed $r$, this is the largest degree with $\rho<0$.  Emptiness of
$W_d^r$ in this degree implies emptiness in every smaller degree:
adding chips to a divisor cannot decrease its rank.  In the other
direction, Baker's existence theorem \cite[Theorem~3.20]{Baker2008}
gives a divisor of rank $r$ and degree at most $d$ on $\Gamma$
whenever $r,d\ge0$ and $\rho(g,r,d)\ge0$.  Adding chips gives a class
in $W_d^r$.  Thus, by Corollary~\ref{cor:finite-theta-cover}, the
theta covers at the critical degrees with $\rho<0$ characterize weak
Brill--Noether generality in the following sense:
$W_d^r$ is nonempty exactly when $\rho(g,r,d)\ge0$, for all $r,d\ge0$.
This criterion makes no assertion about the dimension of a nonempty locus.

For a fixed graph and fixed tests, the cover has a positive margin.
A vertex set of a loopless model remains rank-determining as the
edge lengths vary \cite[Theorems~1.5 and~1.8]{Luo2011}, but uniformity
in the lengths would require additional control of the varying tori
and theta divisors.

\begin{corollary}[Uniform theta separation]
\label{cor:uniform-theta-margin}
Let $u,v\ge0$, $d=g-1+u-v$, and let $A$ be a finite rank-determining
set.  Assume $g\geq1$ and $W_d^u(\Gamma)=\varnothing$.  Equip
$\Pic^{g-1}(\Gamma)$ with its canonical flat metric.  There exists
$\varepsilon>0$, depending on $\Gamma,u,v,A$, such that for every
$[D]\in\Pic^d(\Gamma)$ one can choose
$E\in\Sym^u(A)$ and $F\in\Sym^v(A)$ with
\[
  \operatorname{dist}\bigl([D-E+F],W_{g-1}\bigr)\geq\varepsilon.
\]
\end{corollary}

\begin{proof}
The finite theta-cover criterion shows that the continuous function
\[
  m([D])=
  \max_{E,F}\operatorname{dist}\bigl([D-E+F],W_{g-1}\bigr)
\]
is positive at every point of the compact torus $\Pic^d(\Gamma)$.  Its
minimum is therefore a positive number $\varepsilon$.
\end{proof}

\section{Specialization and Weierstrass weights}\label{sec:connections}

There are two ways to compare higher supports with linear series on
an algebraic curve.  Specializing the subordinate locus gives a subset
of the graph support, and this subset can depend on the lift even
when rank is preserved.  For a rank-preserving lift, restricting first to the small diagonal
gives a different conclusion: the graph divisor determines the total
Wronskian weight specializing to each Weierstrass component.
We explain the distinction and illustrate it on a genus-two curve.

\subsection{Subordinate divisors and no-lift chambers}

Let $X$ be a smooth projective curve over an algebraically closed,
complete, nontrivially valued non-Archimedean field $\mathbb K$
satisfying the standing hypotheses of \cite{BrandtUlirsch2022}.
Fix a semistable model with a section and let $\Gamma$ be the
underlying metric graph of its dual tropical curve.  For a linear
series $\ell=(L,V)$ on $X$, choose $0\ne s_0\in V$ and let $D$ be
the specialization of $\operatorname{div}(s_0)$.  Write $X_k=\Sym^k(X)$
and $\Gamma_k(\ell)\subseteq X_k$ for the subordinate locus of
Appendix~\ref{app:algebraic-subordinate}.

The retraction $\operatorname{trop}_{X_k}$ onto the skeleton
$\Sym^k(\Gamma)$ of $X_k^{\mathrm{an}}$ specializes effective divisors
\cite[Theorem~A]{BrandtUlirsch2022}.  For a closed subscheme
$Z\subseteq X_k$ put
$\operatorname{Trop}_{X_k}(Z)=\operatorname{trop}_{X_k}(Z^{\mathrm{an}})$.

\begin{proposition}[No-lift chambers]\label{prop:no-lift-chambers}
With the notation above,
\begin{equation}\label{eq:no-lift-inclusion}
  \operatorname{Trop}_{X_k}\bigl(\Gamma_k(\ell)\bigr)
  \subseteq \Supp_k(|D|).
\end{equation}
Consequently every obstruction chamber in $\cU_k(D)$ is disjoint from the
tropicalization of the algebraic subordinate locus.
\end{proposition}

\begin{proof}
Let $x\in\Gamma_k(\ell)^{\mathrm{an}}$ and put $\mathbb K_x=\mathcal H(x)$, its
completed residue field.  By the functor-of-points description of the
symmetric power, $x$ determines an effective degree-$k$ divisor $E_x$ on
$X_{\mathbb K_x}$.  Membership in the analytification of the subordinate locus means
that there is a nonzero section $s\in V\otimes_{\mathbb K}\mathbb K_x$ for which
\[
  G_x:=\operatorname{div}(s)-E_x
\]
is effective.  Retraction of effective divisors to the skeleton is additive:
it sends a sum of closed points, with their residue degrees and
multiplicities, to the corresponding sum of their retraction points.  Hence
\[
  \operatorname{trop}\bigl(\operatorname{div}(s)\bigr)
  =\operatorname{trop}_{X_k}(x)+\operatorname{trop}(G_x),
\]
where $\operatorname{trop}(G_x)$ is effective.  In particular,
\[
  \operatorname{trop}_{X_k}(x)
  \leq \operatorname{trop}\bigl(\operatorname{div}(s)\bigr).
\]

After extending $s_0$ to $\mathbb K_x$, the difference
\[
  \operatorname{div}(s)-\operatorname{div}(s_0)
  =\operatorname{div}(s/s_0)
\]
is principal on $X_{\mathbb K_x}$.  Compatibility of the algebraic and tropical
Abel--Jacobi maps with retraction
\cite[Theorem~4.2]{BrandtUlirsch2022} shows that the retractions of these two
divisors determine the same class on the skeleton.  Base change leaves the
retraction of $\operatorname{div}(s_0)$ equal to its original specialization
$D$.  Consequently
\[
  \operatorname{trop}\bigl(\operatorname{div}(s)\bigr)\sim D.
\]
Thus
$\operatorname{trop}_{X_k}(x)$ is dominated by an effective representative of
$|D|$, which is exactly membership in $\Supp_k(|D|)$.
\end{proof}

The reverse inclusion can fail even for a complete series whose rank
is preserved under specialization (Example~\ref{ex:lift-dependence}).

For a complete algebraic series, let
\[
  \Gamma_{k,\geq s}(|L|)
  :=\{E_X\in X_k:r_X(L(-E_X))\geq s\}
\]
with its natural closed degeneracy-locus structure.  The specialization
inequality for metrized complexes gives, for
$0\leq k\leq\deg(L)$,
\[
  \operatorname{Trop}_{X_k}\bigl(\Gamma_{k,\geq s}(|L|)\bigr)
  \subseteq \Supp_{k,\geq s}(D)
\]
for every $s\geq0$.  Indeed, pass to the completed algebraic closure of
the residue field of the analytic point and take a strongly semistable
refinement of the model, subdividing edges as needed.  This does not
change the underlying metric graph.  The specialization inequality of
\cite[Theorem~4.6]{AminiBaker2015}, followed by the forgetful inequality from
the metrized-complex rank to the metric-graph rank, gives the displayed
inclusion.

Write $R(D)$ for the rational functions $\varphi$ on $\Gamma$ with
$D+\operatorname{div}(\varphi)\ge0$.  For an incomplete tropical
series $\Sigma\subseteq R(D)$, the
corresponding condition is the existence of $\varphi\in\Sigma$
with $D+\operatorname{div}(\varphi)\ge E$ \cite{JensenPayne2022}.
Suppose $\Sigma$ is a tropical linear series in the sense of
\cite[Definition~1.4]{ChangEtAl2025}, in particular finitely generated.
For fixed $E$, a finite disjoint union of affine subspaces cuts out
the vanishing locus in the relative interior of each maximal face of
$|\Sigma|$ \cite[Proposition~3.11]{ChangEtAl2025}.  At a nondegenerate
member $D'$, the components of $\Gamma\setminus\supp(D')$ index the
local matroid \cite[Theorem~1.14]{ChangEtAl2025}.  In contrast, our
chambers depend on the complete linear system, with $E$ varying.

\subsection{The small diagonal and Weierstrass weights}

Weighted incidence conditions replace $E$ by
$\sum_i\mu_i(p_i)$ for prescribed multiplicities $\mu_i$;
compare the tropical de~Jonqui\`eres conditions in
\cite[Section~7.2]{BrandtUlirsch2022}.  We consider the case in
which all chips coincide.

Let $D$ have degree $d$ and rank $r\ge0$, and put $n=r+1$.  A point
$p\in\Gamma$ is a tropical Weierstrass point of $D$ exactly when
$|D-n(p)|\ne\varnothing$ \cite[Definitions~1.2 and~1.4]{AminiGierczakRichman2026}.
Thus the small diagonal $\delta_n:p\mapsto n(p)$ recovers the
Weierstrass locus from the first higher support not forced to be full:
\begin{equation}\label{eq:weierstrass-small-diagonal}
  L_W(D)=\delta_n^{-1}\bigl(\Supp_n(|D|)\bigr).
\end{equation}
Put $m=d-n$.  If $m=-1$, both loci are empty.  For $m\ge0$ define
$\beta_{D,n}(E)=[D-E]$ and $\psi_D=\beta_{D,n}\circ\delta_n$.
By \eqref{eq:subordinate-abel-jacobi},
\begin{equation}\label{eq:first-support-effective-pullback}
  \Supp_n(|D|)=\beta_{D,n}^{-1}(W_m),\qquad
  L_W(D)=\psi_D^{-1}(W_m).
\end{equation}
The second description is due to Amini, Gierczak, and Richman
\cite[Remark~3.3]{AminiGierczakRichman2026}, who ask whether it also
recovers the weights of the components of $L_W(D)$
\cite[Question~3.13]{AminiGierczakRichman2026}.  The factorization
through $\Sym^n(\Gamma)$ separates two issues: the dimension of
the intersection in the Picard torus and the behavior of the
diagonal under specialization.

In the cycle $\psi_{D*}[\Gamma]$ below, we push forward the
fundamental cycle of the core obtained by pruning leaf edges.
This preserves the Jacobian and the image of $\psi_D$, since the
Abel--Jacobi map contracts the pruned trees
\cite[Remarks~2.5 and~9.11]{GrossShokrieh2023}.

\begin{proposition}[Codimension obstruction]
\label{prop:weierstrass-codimension-obstruction}
For $0\le r<d$,
\[
  \operatorname{codim}_{\Pic^m(\Gamma)}W_m=g-m=r(K-D)+2.
\]
If $D$ is special, the stable intersection of $\psi_{D*}[\Gamma]$
with $[W_m]$ has negative expected dimension.
\end{proposition}

\begin{proof}
Riemann--Roch gives $g-m=r(K-D)+2\ge1$.  Since $0\le m\le g-1$,
$W_m$ is pure of dimension $m$
\cite[Theorem~8.3]{GrossShokriehTothmeresz2022}.  With the cycle
structure of \cite{GrossShokrieh2023}, the expected dimension is
$1+m-g$, negative for $r(K-D)\ge0$.  Thus ordinary stable intersection
cannot in general recover the nonzero weights of the set-theoretic
inverse image.
\end{proof}

Return to the setup of Proposition~\ref{prop:no-lift-chambers}.
Assume $\mathbb K$ has equicharacteristic zero, $X$ is totally
degenerate with skeleton $\Gamma$, and $\tau:X^{\mathrm{an}}\to\Gamma$
is the retraction.  Take an effective divisor $\mathcal D$ on $X$ with
$L=\mathcal O_X(\mathcal D)$, $\tau_*\mathcal D=D$ and $r_X(L)=r$.

\begin{proposition}[Lift-relative determinant and Wronskian]
\label{prop:lift-relative-determinant-wronskian}
On $X_n=\Sym^n(X)$, the determinant of the square evaluation map
\[
  H^0(X,L)\otimes\mathcal O_{X_n}
  \longrightarrow\mathcal E_{L,n}
\]
defines an effective Cartier divisor $\Sigma_n(L)$ whose support is the
subordinate locus $\Gamma_n(|L|)$.  Its set-theoretic tropicalization
satisfies
\[
  \operatorname{Trop}_{X_n}\bigl(\Sigma_n(L)\bigr)
  \subseteq\Supp_n(|D|).
\]
If $\delta_X:X\to X_n$ is the small diagonal, then
\begin{equation}\label{eq:diagonal-determinant-wronskian}
  \delta_X^*\Sigma_n(L)=\mathcal W(L),
\end{equation}
where $\mathcal W(L)$ is the algebraic Wronskian divisor.
\end{proposition}

\begin{proof}
Proposition~\ref{prop:algebraic-obstruction-open} gives the
determinantal description and nonvanishing, and
Proposition~\ref{prop:no-lift-chambers} gives the inclusion.
The universal divisor pulls back under the small diagonal to the
$(n-1)$st infinitesimal neighborhood of the diagonal in $X\times X$.
Thus $\delta_X^*\mathcal E_{L,n}$ is the bundle of principal parts
of order $n-1$.  In a local parameter the rows of the evaluation
matrix give the derivatives of orders $j=0,\ldots,n-1$ divided by
$j!$.  In characteristic zero the determinant differs from the
ordinary Wronskian by the nonzero constant $\prod_{j=0}^{n-1}(j!)^{-1}$,
so their divisors agree; see \cite[Theorem~11(ii), (iv), (vi)]{Laksov1981}.
\end{proof}

Write $\mu_W(C;D)$ for the intrinsic weight of a component $C$ of $L_W(D)$.

\begin{corollary}[{\cite[Theorems~1.7 and~3.10]{AminiGierczakRichman2026}}]
\label{cor:lift-relative-component-weights}
For every closed connected $A\subseteq\Gamma$ meeting $L_W(D)$ in a
union of components,
\begin{equation}\label{eq:lift-relative-component-mass}
  \frac1n\deg\!\left((\delta_X^*\Sigma_n(L))|_{\tau^{-1}(A)}\right)
  =\sum_{C\subseteq A}\mu_W(C;D),
\end{equation}
where $C$ runs over these components.  In particular, for a finite
Weierstrass locus, $\frac1n\tau_*\mathcal W(L)
=\sum_{p\in L_W(D)}\mu_W(\{p\};D)(p)$.
\end{corollary}

\begin{proof}
By \eqref{eq:diagonal-determinant-wronskian} and
\cite[Theorem~1.7]{AminiGierczakRichman2026}, the normalized Wronskian
weight on the left equals the boundary-slope expression for $A$.
Since $A$ meets $L_W(D)$ in whole components,
\cite[Theorem~3.10]{AminiGierczakRichman2026} identifies this expression
with the sum on the right.  For $A=\Gamma$ the total weights are
$n(d-r+rg)$ on $X$ and $d-r+rg$ on $\Gamma$.
\end{proof}

\begin{example}[The theta graph and the normalization factor]
\label{ex:theta-diagonal-normalization}
On the genus-two theta graph, let $\iota$ reverse each of the three
edges joining $u$ to $v$ and let $m_i$ denote their midpoints.
For $K=(u)+(v)$ the locus
$\Supp_2(|K|)=|K|=\{(p)+(\iota p):p\in\Gamma\}$ is a tripod.
Its leaves $2(m_i)$ form its intersection with the small diagonal.
The three midpoints have gap sequence $(1,3)$ and intrinsic weight
one \cite[Theorem~1.1 and Section~6.5]{AminiKawaguchi2026}.
On the ordered cover $\Gamma^2\to\Sym^2(\Gamma)$, the primitive
directions of the diagonal and the lifted arm at $(m_i,m_i)$ are
$(1,1)$ and $(1,-1)$.  Their lattice index is
\[
  \left|\det\begin{pmatrix}1&1\\[2pt]1&-1\end{pmatrix}\right|=2=r(K)+1.
\]
Dividing by $r(K)+1$ recovers the weight one.  This local calculation
on the ordered cover does not prescribe an intersection convention on
the diagonal of the quotient.
\end{example}

\subsection{Dependence on the lift}

Corollary~\ref{cor:lift-relative-component-weights} determines the
degree on each component after pulling back to the diagonal.  Taking
the tropicalization of the full determinant divisor before restricting
to the diagonal need not give a support determined by $(\Gamma,D)$,
even when the curve and the specialized divisor are both fixed.

\begin{example}[Two rank-preserving lifts of the same divisor]
\label{ex:lift-dependence}
Let $X$ be a totally degenerate genus-two curve with skeleton
$\Gamma=C_1\vee C_2$ over a field as in the proof of
Proposition~\ref{prop:signed-abel-open}.  Let $o$ be the common
vertex, use it as origin on each circle, and write
$C_i^\circ=C_i\setminus\{o\}$.  Choose $p\in C_1^\circ$ and
$q\in C_2^\circ$, and set
\[
  D=(p)+(q)+(-q).
\]
Choose distinct points $x,y,z\in C_1^\circ$ different from $p$ and
satisfying $x+y+z=p$ in the circle group.  Lift $p,x,y,z$ to
$P,X_x,X_y,X_z$ on $X$ and put
\[
  L_1=\omega_X(P),\qquad L_2=\mathcal O_X(X_x+X_y+X_z).
\]
The divisor $D$ and both complete series have degree three and rank
one by Riemann--Roch.  Both bundles specialize to $[D]$: for $L_1$
use the specialization of the canonical class to $[2(o)]$
\cite[Corollary~1.4]{AminiBaker2015}, and for $L_2$ use $x+y+z=p$.
In fact each series has a member specializing to $D$ itself.  Take
a member through a lift of $q$.  Its remaining two points have
specialized Abel coordinates $(p,-q)$.  Both coordinates are nonzero,
so one point specializes to $p$ and the other to $-q$.

Nevertheless,
\[
  (x)+(y)\in\operatorname{Trop}_{X_2}\bigl(\Sigma_2(L_2)\bigr)
             \setminus\operatorname{Trop}_{X_2}\bigl(\Sigma_2(L_1)\bigr).
\]
Indeed, $X_x+X_y$ is subordinate to $|L_2|$.  On the other hand,
$h^0(\omega_X(P))=h^0(\omega_X)=2$, so $P$ is a base point of $|L_1|$.
Over any extension, a subordinate pair for $L_1$ either contains $P$
or is canonical.  Its specialization therefore contains $p$ or has
zero Abel coordinates.  Neither holds for $(x)+(y)$, since $x,y\ne p$
and $x+y=p-z\ne0$.
\end{example}

In particular, the inclusion in Proposition~\ref{prop:no-lift-chambers}
is strict for $L_1$.  Although the two tropicalized supports differ,
the normalized Wronskian degrees along the diagonal agree on each
Weierstrass component by \eqref{eq:lift-relative-component-mass}.

\begin{remark}[The nonspecial theta candidate]
\label{rem:nonspecial-theta-candidate}
Suppose $g\ge1$ and $D$ is nonspecial.  Then $r(K-D)=-1$, so
Riemann--Roch gives $m=g-1$.  For a divisor of degree $g$ on a
bridgeless graph, Richman recovers the break representative by stable
intersection of the translated Abel curve with theta
\cite[Appendix~A, Proposition~A.6]{Richman2024}.  In the present
symmetric power the analogous rational Cartier candidate is
\[
  \mathfrak Z_D^\Theta=\frac1n\,\beta_{D,n}^*[W_{g-1}],
\]
on a refinement admitting this pullback.  The identity
\eqref{eq:first-support-effective-pullback} describes the inverse image
of $W_{g-1}$ set-theoretically.  It remains to determine whether the
diagonal pullback of $\mathfrak Z_D^\Theta$ can be localized naturally
along each connected component $C$ of $L_W(D)$ so that its local
degree equals the intrinsic Weierstrass weight $\mu_W(C;D)$.
\end{remark}

\bibliographystyle{alpha}
\begingroup
\let\standardbibliography\thebibliography
\renewcommand{\thebibliography}[1]{\standardbibliography{#1}%
  \setlength{\itemsep}{2pt plus 1pt}\setlength{\parsep}{0pt}}
\bibliography{references}
\endgroup

\appendix

\section{Subordinate loci on algebraic curves}
\label{app:algebraic-subordinate}

This appendix records the algebraic comparison used in the introduction and
in Proposition~\ref{prop:no-lift-chambers}.  The discussion applies to an
arbitrary, possibly incomplete, linear series.

Let $C$ be a smooth projective irreducible curve over an algebraically closed
field, let $L$ be a line bundle on $C$, and let
$\ell=(L,V)$ be a linear series with $\dim V=r+1$.  Put
$C_k=\Sym^k(C)$.  Let $\Delta_k\subseteq C\times C_k$ be the universal
effective divisor and let $p$ and $q$ denote the two projections.  The
\emph{secant bundle}
\[
  \mathcal E_{L,k}:=q_*\bigl(p^*L|_{\Delta_k}\bigr)
\]
is locally free of rank $k$: the morphism
$q|_{\Delta_k}:\Delta_k\to C_k$ is finite flat of degree $k$, and base change
identifies the fiber over $E\in C_k$ with $H^0(E,L|_E)$.  This is the secant
bundle construction of \cite{Mattuck1965}.  Restriction of sections gives the
evaluation map
\begin{equation}\label{eq:algebraic-evaluation}
  \operatorname{ev}_{\ell,k}:
  V\otimes\mathcal O_{C_k}\longrightarrow\mathcal E_{L,k}.
\end{equation}
The \emph{subordinate locus} and its complementary \emph{algebraic
obstruction open} are
\[
  \Gamma_k(\ell)
  :=\{E\in C_k:V\cap H^0(C,L(-E))\neq0\},
  \qquad
  \cU_k^{\mathrm{alg}}(\ell):=C_k\setminus\Gamma_k(\ell).
\]
We equip $\Gamma_k(\ell)$ with its natural degeneracy-locus scheme structure.

\begin{proposition}[Algebraic obstruction open]
\label{prop:algebraic-obstruction-open}
The subordinate locus of $\ell$ is the determinantal locus
\[
  \Gamma_k(\ell)
  =\{E:\operatorname{rank}(\operatorname{ev}_{\ell,k}|_E)\leq r\}.
\]
It has the following elementary properties.
\begin{enumerate}[label=\textup{(\roman*)}]
\item If $0\leq k\leq r$, then $\Gamma_k(\ell)=C_k$.
\item If $k\geq r+1$, then
  $\cU_k^{\mathrm{alg}}(\ell)$ is a nonempty irreducible Zariski open set.
\item If $k\geq r+1$ and the ground field is $\mathbb C$, then
  $\cU_k^{\mathrm{alg}}(\ell)$ is path-connected in the analytic topology.
\item At the first obstruction degree $k=r+1$, the map
  \eqref{eq:algebraic-evaluation} is square and $\Gamma_{r+1}(\ell)$ is the
  zero scheme of its determinant, which is a section of
  $\det(\mathcal E_{L,r+1})\otimes(\det V)^{-1}$.
\end{enumerate}
\end{proposition}

\begin{proof}
At $E\in C_k$, the kernel of the evaluation map is
$V\cap H^0(C,L(-E))$.  This proves the determinantal description.  If
$k\leq r$, a map from an $(r+1)$-dimensional vector space to a
$k$-dimensional vector space has nonzero kernel, proving~(i).

For the converse range,
\[
  \bigcap_{p\in C}\ker\bigl(V\longrightarrow L|_p\bigr)=0,
\]
because a section vanishing at every point vanishes identically.  We may
therefore choose distinct points $p_1,\ldots,p_{r+1}$ successively so that the
kernel drops at every step.  Indeed, if the current kernel $W\subseteq V$ is
nonzero, choose a nonzero section in $W$; its nonvanishing locus is a nonempty
open subset of $C$, so it contains a point different from the finitely many
points already chosen.  Evaluation there is nonzero on $W$ and hence strictly
decreases its dimension.  After $r+1$ steps the kernel of
\[
  V\longrightarrow\bigoplus_{i=1}^{r+1}L|_{p_i}
\]
is zero.  Thus
$E_0=(p_1)+\cdots+(p_{r+1})$ lies outside
$\Gamma_{r+1}(\ell)$.  Adding arbitrary points preserves injectivity, so the
complement is nonempty for every $k\geq r+1$.  It is Zariski open because
$\Gamma_k(\ell)$ is determinantal, and it is irreducible because $C_k$ is
irreducible.  Over $\mathbb C$, this open set is obtained from the connected
complex manifold $C_k^{\mathrm{an}}$ by deleting a proper complex-analytic
subset, whose strata have real codimension at least two.  To see directly that
the complement is connected, join two of its points by a smooth path in
$C_k^{\mathrm{an}}$ and perturb the path to be transverse to a Whitney
stratification of the deleted subset.  A one-dimensional transverse path
cannot meet a stratum of real codimension at least two.  Thus the two points
are joined inside the complement.  Being open in a manifold, the complement
is locally path-connected and therefore path-connected.  When
$k=r+1$, the two bundles in
\eqref{eq:algebraic-evaluation} have the same rank, so the rank drops exactly
where the determinant vanishes.
\end{proof}

For a complete series $V=H^0(C,L)$ of degree $d$ and $0\leq k\leq d$, let
\[
  a_k:C_k\longrightarrow\Pic^k(C),
  \qquad E\longmapsto\mathcal O_C(E),
  \qquad
  \beta_L:C_k\longrightarrow\Pic^{d-k}(C),
  \qquad E\longmapsto L(-E).
\]
If $W^0_{d-k}(C)$ denotes the locus of effective line-bundle classes and
$[L]-Z:=\{L\otimes M^{-1}:M\in Z\}$, then set-theoretically
\begin{equation}\label{eq:algebraic-subordinate-abel}
  \Gamma_k(|L|)
  =\beta_L^{-1}\bigl(W^0_{d-k}(C)\bigr)
  =a_k^{-1}\bigl([L]-W^0_{d-k}(C)\bigr).
\end{equation}
This is the direct algebraic counterpart of
\eqref{eq:subordinate-abel-jacobi}.  The classical subordinate loci, their
secant-bundle construction, and their cycle classes are studied in
\cite{Mattuck1965,AproduSernesi2017,BastianelliKouvidakisLopezViviani2020}.
The closed locus $\Gamma_k(\ell)$ itself can be reducible, although it is pure
$r$-dimensional for $r\leq k\leq\deg(L)$
\cite[Fact~5.1]{BastianelliKouvidakisLopezViviani2020}.  More general secant
degeneracy loci can exhibit excess dimension \cite{AproduSernesi2017}.
Proposition~\ref{prop:algebraic-obstruction-open} concerns the simpler topology of
the open complement.

In rank zero, $V$ is one-dimensional and its unique nonzero section up to
scale has an effective zero divisor $A$.  Set-theoretically, the underlying
set of $\Gamma_1(\ell)$ is $\supp(A)$, and hence
$C\setminus\Gamma_1(\ell)=C\setminus\supp(A)$,
so the algebraic rank-zero omitted-support locus is simply the complement of
a finite support; no additional boundary condition appears.  If the series
is complete, $A$ is the unique effective divisor in $|L|$.  On a metric
graph, by contrast, a rank-zero complete linear system need not consist of one
divisor.  Its omitted-support locus is a nonempty special open set in
divisor degree $g\geq1$ by Theorem~\ref{thm:intro-higher-degree}\ref{itm:degree-one},
but can split into several such sets in degree $g-1$.  At
every obstruction degree $k\geq r+1$, the algebraic complement remains a
single irreducible Zariski open,
while the tropical complement can acquire several distinct chambers.

\section{A second proof by Dhar burning}\label{app:burning-proof}

We give a componentwise proof of
Theorem~\ref{thm:intro-higher-degree}\ref{itm:degree-one}.  With $B$ the unique
break representative and $p\notin\Supp(|D|)$, it identifies the omitted
locus as the component of $\Gamma\setminus\supp(B)$ containing $p$.
We use the rooted orientation and reduced-point criterion from
Section~\ref{sec:path-proof}, but not the unique-path identity.

\emph{Secondary burning.}
Let $A$ be an effective divisor of degree $g$ that is $p$-reduced with
$A(p)=0$, and let $V_0$ be the component of $\Gamma\setminus\supp(A)$
containing $p$.  We claim that $A$ is not $q$-reduced for any point
$q$ in any other component $V$.

Take a $p$-connected acyclic orientation $\cO$ with $A=D_{\cO}+(p)$
as constructed in Section~\ref{sec:path-proof}.  Subdivide at $p,q$,
the support of $A$, all branch points, and all changes of orientation.
Insert an interior vertex on any edge in $\overline V$ with both ends
on $\partial V$.  Cutting at the boundary of $V$ now gives a connected
internal graph with $n\ge1$ vertices and $m$ internal edges, together
with its boundary half-edges.  Let $h$ count those half-edges oriented
from the boundary into $V$.  Each internal vertex has indegree one,
since $A$ vanishes on $V$ and $p\notin V$.  Summing indegrees gives
$n=m+h$.  Connectedness gives $m\ge n-1$, whereas a directed path
from $p$ to $q$ must enter $V$, so $h\ge1$.  Hence $m=n-1$ and $h=1$.

The internal graph is thus a tree oriented away from its unique entrance
germ $e$, based at a point $v\in\partial V$.  No second germ at $v$
belongs to $V$: it would be directed from $V$ to $v$, and the path
through the tree from $e$ to that germ would complete a directed
cycle.  Also $A(v)\ge1$, since $\partial V\subseteq\supp(A)$.

Start the ordinary Dhar fire at $q$.  We may burn the chip-free
component $V$ first.  It attacks $v$ along $e$ and is stopped by a chip
there.  Every other attack leaving $V$ follows $\cO$.  As long as $v$
remains unburnt, these subsequent attacks continue to follow $\cO$.
Indeed, the source $p$ cannot be attacked along an incoming edge; at
any other vertex $x\ne v$ attacked from $j$ burnt directions we have
$j\le\indeg_{\cO}(x)=A(x)+1$.  For $x$ to burn we need $j>A(x)$,
so all its incoming directions have burnt and its newly exposed edges
are outgoing.  This proves the assertion by induction on the burnt
vertices.  A first additional attack at $v$ would therefore give a
directed path from an exit of $V$ back to $v$.  The entrance $e$ and
the directed tree already give a directed path from $v$ to that exit,
contradicting acyclicity.  Thus $v$ never burns.

The final unburnt component $X$ containing $v$ is nonempty, closed,
connected, and disjoint from $q$.  Each $x\in\partial X$ has received
$\outdeg_X(x)$ attacks without burning, so $A(x)\ge\outdeg_X(x)$.
This saturated subgraph proves that $A$ is not $q$-reduced.

\begin{proof}[Second proof of Theorem~\ref{thm:intro-higher-degree}\ref{itm:degree-one}]
Let $B$ be the break representative of $[D]$.  Since $r(D)=0$, choose
$p\notin\Supp(|D|)$.  By \eqref{eq:reduced-point-criterion}, $B$ is
$p$-reduced and $B(p)=0$.  As the root varies through the component
$V_0$ of $\Gamma\setminus\supp(B)$ containing $p$, the same divisor
remains reduced \cite[Corollary~2.17(ii)]{Luo2011}.  Hence all of $V_0$
lies outside $\Supp(|D|)$ by \eqref{eq:reduced-point-criterion}.  On
every other component secondary burning shows that $B$ is not reduced
at any root, so \eqref{eq:reduced-point-criterion} puts the whole
component in $\Supp(|D|)$.  Since $\supp(B)\subseteq\Supp(|D|)$ as
well, the omitted locus equals $V_0$, the component containing $p$.
By the special-open decomposition \cite[Lemma~3.7]{Luo2011}, the omitted
locus is a nonempty special open set.
\end{proof}

\section{A polyhedral proof of the connectivity range}
\label{app:polyhedral-connectivity}

We give a proof of Theorem~\ref{thm:intro-higher-degree}\ref{itm:interior-connectivity}
and~\ref{itm:high-connectivity} using only the geometry of effective
classes on the graph.  For $2\le k<g$, the key point is that the
$k$-dimensional cells of $W_k$ can be joined through faces of dimension
$k-1$.  We begin with the graph-theoretic exchange argument.

\begin{lemma}[Exchanging incident cotree edges]\label{lem:cotree-exchange}
Let $G$ be a finite connected bridgeless graph of genus $g$, and let
$1\le k\le g$.  Any two $k$-element sets $I\subseteq E(G)$ for which
$G-I$ is connected can be joined by a sequence of such sets, each
obtained from the preceding one by replacing an edge with an incident edge.
Here edge deletion retains all vertices.
\end{lemma}

\begin{proof}
Fix $k-1$ deleted edges $J$ for which $G-J$ is connected.
If $L$ is a connected edge subgraph of
$G-J$ and each edge of $L$ lies on a cycle in $G-J$, the remaining
deleted edge can be moved between any two edges of $L$.  Indeed, follow
a sequence of incident edges in $L$.  Each deletion leaves $G-J$
connected because the deleted edge lies on a cycle.

Fix a spanning tree $T_*$ of $G$.  Starting from $I$, choose a spanning
tree $T$ of $G-I$.  We first move $I$ off $T_*$.  For
$e\in T_*\setminus T$, the unique cycle of $T+e$ contains an edge
$f\in T\setminus T_*$.  Replace $T$ by $T+e-f$.  If $e\notin I$, keep
$I$ unchanged.  If $e\in I$, hold $J=I\setminus\{e\}$ fixed and move
the deletion from $e$ to $f$ along that cycle by the preceding observation.
In either case the resulting set avoids the new tree.  Each exchange
increases $|T\cap T_*|$, so we reach a set disjoint from $T_*$.

It remains to connect the $k$-subsets of $E(G)\setminus T_*$.  For each
edge $e$ outside $T_*$, write $C_e$ for the unique cycle of $T_*+e$.
These cycles cover $G$: deleting any tree edge defines a cut crossed by
some edge outside the tree, since $G$ has no bridges.  Thus the graph on
the cotree edges joining $e$ and $f$ when $C_e$ and $C_f$ share a vertex
is connected.  On a connected graph any $k$-subset can be moved to any
other by moving one element at a time to an unoccupied neighbor: adjacent
transpositions generate all permutations, and transpositions preserving
the subset may be omitted.  To carry out such a move from $e$ to $f$ in
$G$, fix the other $k-1$ deletions.  The connected union $C_e\cup C_f$
avoids them, and every edge of the union lies on one of the two cycles.
The same observation moves the deletion from $e$ to $f$ by incident
exchanges, as required.
\end{proof}

\begin{proposition}[Removing a set of codimension at least two from \(W_k\)]
\label{prop:effective-class-deletion}
Let $2\le k\le g$.  If $Z\subseteq\Pic^k(\Gamma)$ is a closed finite
polyhedral set of dimension at most $k-2$, then $W_k\setminus Z$ is
nonempty and path-connected.
\end{proposition}

\begin{proof}
First contract all bridges.  Harmonic one-forms vanish on a bridge, and
contraction identifies the cycle lattices with their period pairings.
It therefore identifies the Picard tori and their Abel--Jacobi images:
an effective divisor pushes forward to an effective divisor, and any
effective divisor on the contracted graph lifts chip by chip.  It suffices
to prove the assertion about $W_k$ on a bridgeless model $G$.

For each $k$-element set $I$ of edges with $G-I$ connected, put
$P_I=\prod_{e\in I}[0,\ell_e]$, where $\ell_e$ is the length of $e$.
Let $\alpha_I:P_I\to W_k$ send the positions of one chip on each closed
edge of $I$ to the class of their sum.  The sets $\alpha_I(P_I)$ cover
$W_k$.  Indeed, every effective class of degree $k\le g$ has a semibreak
representative: its chips can be placed on distinct closed edges outside a
spanning tree \cite[Theorem~A and Section~8.2]{GrossShokriehTothmeresz2022}.
The use of closed edges allows several chips to coincide at a vertex.

Each $\alpha_I$ lifts to an affine map of rank $k$ into the universal
cover of the Picard torus.  To see this, take a spanning tree of $G-I$.
The fundamental cycle of each $e\in I$, oriented along $e$, gives a
harmonic one-form with coefficient one on $e$ and zero on the other
edges of $I$.  Integrating these forms distinguishes the $k$ moving
directions.  Consequently $\alpha_I^{-1}(Z)$ has dimension at most $k-2$.
It is finite polyhedral, since the lifted image of $P_I$ is bounded and
meets only finitely many translates of bounded lifts of the cells of $Z$.

The complement of such a set in the closed box $P_I$ is nonempty and
path-connected.  Given two points of the complement, the rays from
either point through the deleted set have union of dimension at most
$k-1$.  Choose an interior point off these rays.  The two segments to
that point give a path in the complement, including when an endpoint
lies on the boundary of the box.  The image of the complement under
$\alpha_I$ is $\alpha_I(P_I)\setminus Z$, which is thus path-connected.

Finally, suppose that $I'$ is obtained from $I$ by replacing $e$ with
an incident edge $f$.  Placing the exchanged chip at a common vertex
of $e$ and $f$ gives both boxes the same family of divisor classes as
the other $k-1$ chips vary.  Its dimension is $k-1$ by the independence
just proved, so this family contains a class outside $Z$.  Thus
$\alpha_I(P_I)\setminus Z$ and $\alpha_{I'}(P_{I'})\setminus Z$
intersect.  Lemma~\ref{lem:cotree-exchange} joins any two boxes by such
exchanges.  Their path-connected complements therefore have
path-connected union $W_k\setminus Z$.
\end{proof}

\begin{proof}[Alternative proof of Theorem~\ref{thm:intro-higher-degree}\ref{itm:interior-connectivity}
and~\ref{itm:high-connectivity}]
Let $d=\deg D$.  For $d<k$ the obstruction locus is the whole
symmetric product.  For $d\ge k$, put $m=d-k$ and consider
$V=W_k\setminus([D]-W_m)$ as in Section~\ref{subsec:connectivity-range}.
If $2\le k<g$ and $d\le2k-2$, the closed polyhedral set $[D]-W_m$
has dimension at most $m\le k-2$, being a piecewise affine image of
$\Sym^m(\Gamma)$.  Proposition~\ref{prop:effective-class-deletion}
makes $V$ nonempty and path-connected.

If $k\ge g$, Riemann--Roch gives $W_k=\Pic^k(\Gamma)$, so the map
$x\mapsto[D]-x$ identifies $V$ with $\Pic^m(\Gamma)\setminus W_m$.
This complement is empty if $m\ge g$.  Otherwise, choose an effective
$T$ of degree $g-1-m$.  Since $W_m+[T]\subseteq W_{g-1}$, the
complement contains $O-[T]$, which is connected and dense by the
Voronoi description of $O$.  Hence $V$ is nonempty and connected.
In both ranges the closed Abel map with connected fibers gives the
claim for $\cU_k(D)$.
\end{proof}

\end{document}